\documentclass[12pt]{article}

\usepackage{amsmath, amssymb, amsthm}
\usepackage[margin=2.5cm]{geometry}
\usepackage{hyperref}

\newtheorem{theorem}{Theorem}
\newtheorem{lemma}{Lemma}
\newtheorem{proposition}{Proposition}
\newtheorem{corollary}{Corollary}
\newtheorem{conjecture}{Conjecture}
\theoremstyle{definition}
\newtheorem{definition}{Definition}
\newtheorem{example}{Example}
\theoremstyle{remark}
\newtheorem{remark}{Remark}

\newcommand{\E}{\mathbb{E}}
\newcommand{\Prob}{\mathbb{P}}
\DeclareMathOperator{\Var}{VaR}

\begin{document}

\title{One pays for all:\\ mutually beneficial risk sharing for infinite-mean losses}

\author{Seva Shneer\\
School of MACS, Heriot-Watt University, Edinburgh, UK}

\date{}

\maketitle

\begin{abstract}
Pooling extremely heavy-tailed losses, such as those arising from catastrophic events, is problematic: when losses have infinite mean, proportional risk sharing can make every agent worse off. We show that non-linear risk sharing overcomes this failure. Under the arrangement we propose, the agent with the largest realised loss pays the aggregate loss of the pool, while all other agents pay nothing. For independent and identically distributed losses from a new class $\mathcal{S}_2$, every agent's payment is smaller than the agent's original loss in first-order stochastic dominance, and every agent benefits further as the pool grows. 

The class $\mathcal{S}_2$ consists of the distributions $F$ on $[0,\infty)$ such that $\Prob(X_1+X_2>x)\le 2\Prob(X_1>x)$ for all $x\ge 0$, where $X_1,X_2$ are independent with distribution $F$. Every non-degenerate member of $\mathcal{S}_2$ satisfies $\E\sqrt{X_1} = \infty$, and tractable sufficient conditions show that $\mathcal{S}_2$ contains Pareto and Fr\'echet distributions with tail index at most $1/2$, the L\'evy distribution and many other heavy-tailed models. 

We also show that for Pareto losses with a common tail index at most $1/2$ but different scales, the arrangement benefits both agents in any pool of two and, in larger pools, every agent whose fellow agents share a common scale. For Pareto losses with tail index in $(1/2,1)$, where stochastic dominance fails, the arrangement still reduces value-at-risk at moderate confidence levels; for two agents, we identify explicitly the level beyond which the comparison is reversed.
\end{abstract}



\section{Introduction} \label{sec:intro}

\subsection{Motivation}

Many of the losses that are hardest to insure are caused by catastrophic events: floods, wildfires and tropical cyclones, earthquakes, pandemics, large industrial or nuclear accidents, and major cyber incidents. Such losses are extremely heavy-tailed, and, for several types of catastrophic losses, statistical analyses report power-law tails with tail index below one, so that the fitted loss distribution has infinite mean; see, for instance, \cite{NEC06, IJW09, HW12, CT16, CT20} and the references therein. In climate economics, fat-tailed damage distributions have been argued to be a structural consequence of the uncertainty about the climate system itself \cite{W09}. Infinite-mean models should, of course, not be taken literally, as actual losses are bounded by the exposed wealth. They are, however, an appropriate description of losses whose behaviour over the range relevant for risk management is dominated by the largest observations, and they are used as such in insurance and risk management \cite{EKM97, NEC06}.

The classical response to large losses is to share them. Pooling and proportional sharing reduce risk through diversification as long as losses are not too heavy-tailed: if $X_1, \ldots, X_n$ are independent and identically distributed with finite mean and $\theta_1, \ldots, \theta_n \ge 0$ with $\sum_i \theta_i = 1$, then $\sum_i \theta_i X_i$ is smaller than $X_1$ in convex order, so that every risk-averse agent benefits from pooling \cite{SS07, DDGK05}. For extremely heavy-tailed losses, this mechanism breaks down. Value-at-risk becomes superadditive \cite{IW07, I09, ELW09, ME13}, and catastrophe insurance markets may fail to form even when they would be beneficial \cite{IJW09}. Strikingly, a recent series of papers has shown that, for many independent losses with infinite mean, including Pareto losses, every convex combination $\sum_i \theta_i X_i$ is larger than a single loss in first-order stochastic dominance \cite{CEW, ALO24, CS26, M24}, and, even more surprisingly, that a more balanced split is stochastically larger, so that the equal split $\theta_i = 1/n$ is the worst of all \cite{CHSZ25}. In this situation, proportional risk sharing makes every agent worse off under every criterion that is monotone with respect to first-order stochastic dominance, whatever the agent's attitude towards risk.

This raises a natural question: can agents facing extremely heavy-tailed losses benefit from sharing their risks at all? In this paper we show that they can, provided risks are shared in a non-linear way. We consider $n$ agents, where agent $i$ faces the loss $X_i$, and the losses are independent. We study the following arrangement: the agent with the largest loss pays the aggregate loss
$$
T = \sum_{i=1}^n X_i
$$
of the pool, and all other agents pay nothing. We refer to it as the {\em one-pays-for-all} arrangement.

The intuition behind the arrangement is the principle of a single big jump: for extremely heavy-tailed losses, a sum of several losses is typically dominated by its largest term \cite{FKZ13}. The agent with the largest loss therefore pays his or her own loss plus a comparatively modest surcharge, while all other agents are relieved of their losses entirely. In distributional terms, when the losses are identically distributed, the payment of each agent under the arrangement is a compound sum of a random number of losses with mean one, equal to $n$ with probability $1/n$ and to $0$ otherwise: the arrangement does not split losses between agents, but redistributes the number of losses that each agent pays.

At first sight, assigning the aggregate loss to the agent with the largest realised loss may appear to penalise the agent who is already most severely affected. For the extremely heavy-tailed losses considered here, however, the argument described above shows that this interpretation is misleading. Due to the single-big-jump principle, the agent with the largest loss already bears most of the aggregate loss, and the arrangement adds the remaining, typically much smaller, losses to that agent's own loss. Conversely, an agent is never required to contribute when another agent has suffered a larger loss. Thus, although the arrangement is deliberately stylised, it allocates smaller losses towards the largest one rather than transferring the largest loss to agents with substantially smaller claims. The results below show that this state-dependent asymmetry produces a benefit for every agent.

\subsection{Main results}

Our analysis rests on a new class of distributions, which we denote by $\mathcal{S}_2$. A distribution $F$ on $[0,\infty)$ belongs to $\mathcal{S}_2$ if, for independent random variables $X_1, X_2$ with distribution $F$,
$$
\Prob(X_1 + X_2 > x) \le 2\, \Prob(X_1 > x) \qquad \text{for all } x \ge 0.
$$
Only extremely heavy-tailed distributions satisfy this inequality: if $F \in \mathcal{S}_2$ is not concentrated at $0$, then $\E\min(X_1, X_2) = \infty$, and hence $\E\sqrt{X_1} = \infty$ (Proposition \ref{prop:basic}). Within the Pareto family, this moment condition is also sufficient: the Pareto distribution with tail index $\alpha$ belongs to $\mathcal{S}_2$ if and only if $\alpha \le 1/2$, i.e. if and only if $\E\sqrt{X_1} = \infty$. Theorem \ref{thm:equiv} shows that the inequality defining $\mathcal{S}_2$ is equivalent to several other properties. In particular, it is equivalent to the stochastic dominance $X_1 + \ldots + X_M \le_{st} X_1$ for every random number $M$ of summands with $\E(M) = 1$, independent of the $X_i$'s, and to the property that $M \le_{icv} M'$ implies $X_1 + \ldots + X_M \le_{st} X_1 + \ldots + X_{M'}$. In insurance terms, for claims with a distribution in $\mathcal{S}_2$, a random number of claims with mean one is stochastically smaller than a single claim, and more variable claim numbers lead to stochastically smaller aggregate claims. This presents a striking contrast to the finite-mean case.

Our main application concerns risk sharing among agents with independent and identically distributed losses. Theorem \ref{thm:dominance} shows that, if the losses have a distribution in $\mathcal{S}_2$, the one-pays-for-all arrangement is better than no risk sharing for every agent simultaneously, in the sense of first-order stochastic dominance, and that the larger the pool, the more beneficial the arrangement is for every agent. Every agent therefore prefers the arrangement under any criterion that is monotone with respect to first-order stochastic dominance, including expected utility with an increasing utility function, all distortion risk measures, and the value-at-risk at every level. For two agents, membership of the loss distribution in $\mathcal{S}_2$ is also necessary for this conclusion. Such a simultaneous improvement for all agents is only possible because the losses have infinite mean: with finite means, it would force every agent's payment to have the same distribution as the agent's own loss, and, in fact, every risk-averse agent then prefers no risk sharing (Proposition \ref{prop:finite_mean}). A numerical illustration with Pareto losses (Table \ref{tab:illustration}) shows that the reduction of the value-at-risk can be substantial: for instance, for a tail index of $0.3$ and a pool of $20$ agents, the value-at-risk at level $1\%$ of every agent is reduced by about $23\%$, whereas proportional risk sharing would multiply it by about $1000$.

As far as the distribution of each agent's payment is concerned, the paying agent could equally be chosen at random. Letting the agent with the largest loss pay is, however, singled out by a natural fairness requirement: it is the only rule in which one agent pays for all and no agent ever pays towards a loss larger than his or her own (Proposition \ref{prop:fair}). It is also the one-payer rule that redistributes the least, and, for two agents, the surcharge paid by the paying agent on top of his or her own loss is moderate, whereas it has infinite mean under the alternative rules (Proposition \ref{prop:surcharge}). Moreover, among all symmetric rules that assign every loss entirely to one agent without looking at the sizes of the losses, one-payer rules give every agent the stochastically smallest payment (Proposition \ref{prop:assign}).

We then describe the class $\mathcal{S}_2$ and provide some sufficient and some necessary conditions for a distribution to belong to this class. The class $\mathcal{A}$ of distributions for which $x \mapsto 1/\overline{F}(x)^2$ is subadditive consists exactly of the distributions of non-decreasing superadditive transformations of a Pareto random variable with tail index $1/2$ (Lemma \ref{lem:repr}), and it is contained in $\mathcal{S}_2$ (Theorem \ref{thm:A_in_S2}). A stronger, star-shapedness condition can be checked on the distribution of $X^{-1/2}$ (Proposition \ref{prop:inverse}). These conditions cover Pareto and Fr\'echet distributions with tail index at most $1/2$, the L\'evy distribution, log-Pareto distributions, and their mixtures. Conversely, all non-degenerate members of $\mathcal{S}_2$ satisfy $\E\min(X_1,X_2) = \infty$, and hence $\E\sqrt{X_1} = \infty$, and are subexponential. Regularly varying distributions with tail index above $1/2$ do not belong to $\mathcal{S}_2$, and membership in $\mathcal{S}_2$ is not determined by the tail of the distribution alone (Propositions \ref{prop:basic}, \ref{prop:rv} and \ref{prop:tail_alone}).

We next consider heterogeneous agents with Pareto losses with a common tail index $\alpha \le 1/2$ but different scales. We show that, under the one-pays-for-all arrangement, the expected number of agents whose payment exceeds any given level always decreases (Proposition \ref{prop:aggregate}). Using the fact that, for such losses, the assignment of loss values to agents is uniform among all assignments compatible with the scales (Lemma \ref{lem:conditioned}), we show that every agent whose fellow agents share a common scale benefits from the arrangement, so that, in particular, both agents benefit in a pool of two, whatever their scales (Theorem \ref{thm:common} and Corollary \ref{cor:two}). Numerical evidence suggests that every agent benefits for arbitrary scales.

Finally, we consider Pareto losses with tail index $\alpha \in (1/2,1)$, which have infinite mean but do not belong to $\mathcal{S}_2$. For any number of agents, the arrangement then increases the value-at-risk of every agent at sufficiently extreme levels (Proposition \ref{prop:far_tail}), while it reduces it at moderate levels, and, for two agents, we identify the threshold level $\gamma_\alpha$ between the two regimes explicitly (Theorem \ref{thm:two_beyond}). When losses only occur with a small probability $p$, this threshold is scaled down to $\gamma_\alpha p$ (Remark \ref{rem:freq_sev}), so that the arrangement may remain beneficial at the levels used in practice.

\subsection{Related literature}

\paragraph{Diversification with infinite-mean losses.} The failure of diversification for extremely heavy-tailed risks is well documented. Ibragimov and Walden \cite{IW07} and Ibragimov \cite{I09} showed that, when losses have tail index below one, diversification may increase the riskiness of a portfolio, in particular in terms of value-at-risk, and Ibragimov, Jaffee and Walden \cite{IJW09} showed that this may lead to nondiversification traps, in which catastrophe insurance markets fail to form although risk sharing would be beneficial. Superadditivity of value-at-risk for infinite-mean losses is also discussed in \cite{ELW09, ME13}. Chen, Embrechts and Wang \cite{CEW} proved that, for independent Pareto random variables with infinite mean, any convex combination is larger than a single one in first-order stochastic dominance, and this result has since been extended to further classes of heavy-tailed distributions and dependence structures \cite{ALO24, CHWZ24, M24}; see also \cite{CEW24} for risk exchanges between agents facing infinite-mean Pareto losses.
Two related papers study classes of distributions for which proportional sharing fails. In \cite{CS26}, a class of distributions defined by the subadditivity of $x \mapsto -\log F(1/x)$ is introduced; it contains, among others, the Pareto, Fr\'echet and Burr distributions with infinite mean. Within this class, any weighted average of identically distributed losses is larger than a single loss in first-order stochastic dominance, even when the losses are negatively lower orthant dependent, and a version for non-identically distributed losses compares a weighted average with the corresponding mixture of distributions. In \cite{CHSZ25}, the class of inverted concave distributions, for which $x \mapsto \overline{F}(1/x)$ is concave, is introduced, and it is shown that, within this class, a linear combination of independent and identically distributed losses is stochastically larger when its weight vector is smaller in majorization order; for compound Poisson losses, this property holds if and only if the claim-size distribution is inverted concave. These results bound the tail of a sum of very heavy-tailed losses from below. The class $\mathcal{S}_2$ is instead defined by an upper bound, $\Prob(X_1+X_2>x) \le 2\Prob(X_1>x)$, and it is this bound that makes non-linear risk sharing beneficial. The critical tail index also differs: the classes of \cite{CS26, CHSZ25} contain Pareto distributions with tail index up to $1$, whereas $\mathcal{S}_2$ contains them only up to $1/2$; indeed, every non-degenerate member of $\mathcal{S}_2$ satisfies $\E\sqrt{X} = \infty$. Accordingly, the distribution of $1/X$, which is central in \cite{CS26, CHSZ25}, is replaced by that of $X^{-1/2}$ in our sufficient conditions (Proposition \ref{prop:inverse}). If $X^{-1/2}$ has a concave distribution function, then so does $1/X$, as $\Prob(1/X \le x) = \Prob(X^{-1/2} \le \sqrt{x})$; such distributions with essential infimum $0$ are therefore inverted concave, so that, for them, proportional sharing makes every agent worse off, whereas the one-pays-for-all arrangement makes every agent better off.
The common message of this literature is that linear risk sharing does not help when losses have infinite mean. Boonen and Chiu \cite{BC26} show that non-linear rules can help in a pool that also contains agents with finite-mean losses, by splitting each infinite-mean loss into a finite-mean part, which is shared, and a residual part, which is retained. Our contribution is to show that non-linear risk sharing can help even in a pool consisting only of infinite-mean losses: for losses with a distribution in $\mathcal{S}_2$, which includes Pareto distributions with tail index at most $1/2$, the one-pays-for-all arrangement makes every agent better off in first-order stochastic dominance. Classes of distributions defined as increasing transformations of a Pareto random variable have also been used in this literature \cite{CHWZ24}; our class $\mathcal{A}$ is of this type, with a Pareto random variable with tail index $1/2$ and superadditive transformations.

\paragraph{Optimal risk sharing.} The theory of optimal risk sharing goes back to Borch \cite{B62}, who characterised Pareto-optimal risk sharing among expected-utility maximisers; for risk-averse agents, optimal allocations are comonotone, and any allocation can be improved upon by a comonotone one \cite{LM94, LR08}. For agents using convex or monetary risk measures, optimal risk sharing reduces to the inf-convolution of the risk measures \cite{BEK05, JST08, FS08}. For quantile-based risk measures such as the value-at-risk, Embrechts, Liu and Wang \cite{ELW18} showed that optimal allocations are typically not comonotone and are of tranche type. More recently, counter-monotonic allocations, under which at most one agent receives a non-trivial share of the aggregate, have been studied in \cite{LLW23, LLW24}. In the terminology of \cite{LLW24}, where outcomes are payoffs, such allocations are ``jackpot'' allocations, under which all agents but one obtain the worst possible outcome, or ``scapegoat'' allocations, under which all agents but one obtain the best possible outcome; the one-pays-for-all arrangement is a scapegoat allocation, as all agents but one pay nothing. It is shown in \cite{LLW24} that, given an external randomisation device, every allocation of non-negative risks with finite mean can be replaced by a jackpot allocation whose components are larger in the convex order. Consequently, Pareto-optimal allocations among strictly risk-seeking expected-utility agents are jackpot or scapegoat allocations, depending on whether outcomes are bounded from below or from above, and jackpot allocations can also be Pareto optimal for rank-dependent utility agents with inverse-S-shaped probability weighting when gains are moderate. In the explicit construction of \cite{LLW24}, applied to the losses $X_1, \ldots, X_n$, a single agent pays the aggregate loss, selected at random with probability proportional to the agent's own loss. For independent and identically distributed losses, by symmetry, this allocation has the same marginal distributions as the one-pays-for-all arrangement (cf.\ Lemma \ref{lem:reduction}). Hence, for losses with finite mean, every agent's payment is riskier than the agent's loss in the convex order, in line with Proposition \ref{prop:finite_mean}, whereas for losses in $\mathcal{S}_2$ every agent's payment is smaller than the agent's loss in first-order stochastic dominance, by Theorem \ref{thm:dominance}. In contrast with \cite{LLW24}, we make no assumption on the agents' preferences beyond monotonicity: the advantage of the arrangement stems entirely from the extreme heaviness of the tails of the losses. Moreover, under the one-pays-for-all arrangement, the payer is determined by the realised losses, without external randomisation, and an agent never pays when another agent has suffered a larger loss, as required by the fairness condition of Proposition \ref{prop:fair}; under the random selection of \cite{LLW24}, this can happen. Our optimality result is restricted to rules that assign every loss entirely to one agent, as unrestricted optimal allocations for quantile-based criteria are known to be of a different nature \cite{ELW18}.

\paragraph{Peer-to-peer insurance and catastrophe risk pools.} Our setting is close in spirit to peer-to-peer insurance and mutual aid, where a group of agents agrees on a rule for sharing their losses without an insurer; see \cite{DD12, DDR22, AF22, FLT23} and the references therein. A prominent example is the conditional mean risk-sharing rule of \cite{DD12}, under which agent $j$ pays $\E(X_j \mid T)$; for exchangeable losses, this reduces to equal proportional sharing. The desirable properties of risk-sharing rules discussed in this literature, such as actuarial fairness, are typically formulated in terms of expected payments, which are infinite in our setting. Our fairness requirement, that no agent pays towards a loss larger than his or her own, is instead an ex-post property of the realised allocation. Closest to our work, \cite{BC26} construct non-linear peer-to-peer rules for pools in which agents with finite-mean losses and agents with infinite-mean Pareto losses coexist. Each infinite-mean loss is split into a finite-mean part, obtained either by a quantile transformation or by a limit on the loss, which is shared uniformly with all agents, and a residual part, which the agent retains. The benefit to the finite-mean agents is established in the convex order, while the benefit to the infinite-mean agents is supported by numerical comparisons of quantiles. By contrast, the one-pays-for-all arrangement does not split losses, requires no agents with finite-mean losses in the pool, and benefits every agent in first-order stochastic dominance, without any assumption on preferences. Catastrophe risks pose well-known challenges for insurance and reinsurance markets \cite{JR97, F01, C08, KMK09}, and our results suggest that, for extremely heavy-tailed losses, pooling arrangements that do not split losses may be preferable to proportional ones.

\paragraph{Heavy-tailed sums and stochastic orders.} The behaviour of sums of heavy-tailed random variables is the subject of a vast literature; see \cite{C64, EKM97, FKZ13} for subexponential distributions which are defined by the requirement that $\lim_{x \to \infty} \Prob(X_1 + X_2 > x)/\Prob(X_1 > x) = 2$. It was shown in \cite{FK07} that for every heavy-tailed distribution (defined as a distribution for which all exponential moments are infinite) on $[0,\infty)$, $\liminf_{x \to \infty} \Prob(X_1 + X_2 > x)/\Prob(X_1 > x) = 2$.
The class $\mathcal{S}_2$ is, in contrast, defined by a non-asymptotic inequality that must hold at every level, and we show that it characterises a number of stochastic comparisons of compound sums. Comparisons of compound sums under stochastic orderings of the number of summands are classical \cite{SS07, MS02, DDGK05}: for instance, $M \le_{icx} M'$ implies $X_1 + \ldots + X_M \le_{icx} X_1 + \ldots + X_{M'}$ for any non-negative summands. Our Theorem \ref{thm:equiv} gives a comparison of a different nature, in the sense of first-order stochastic dominance and in the opposite direction, which holds precisely for distributions in $\mathcal{S}_2$. The L\'evy distribution, the positive stable distribution with index $1/2$ \cite{ST94}, plays the role of a boundary case for our class, as the inequality defining $\mathcal{S}_2$ is asymptotically sharp for it. Finally, the representation of the payments under the one-pays-for-all arrangement used in Section \ref{sec:iid} coincides with the conditional Monte Carlo estimator of Asmussen and Kroese \cite{AK06} for tails of heavy-tailed sums, which we use for our numerical illustration.

\subsection{Organisation of the paper}

In Section \ref{sec:class}, we introduce the class $\mathcal{S}_2$ and prove the equivalence of the properties discussed above. In Section \ref{sec:iid}, we introduce the one-pays-for-all arrangement for agents with independent and identically distributed losses, prove that it is beneficial for every agent when the losses have a distribution in $\mathcal{S}_2$, illustrate the size of the effect numerically, and discuss fairness and optimality. Sections \ref{sec:sufficient} and \ref{sec:necessary} give sufficient and necessary conditions for membership in $\mathcal{S}_2$, respectively. In Section \ref{sec:noniid}, we consider heterogeneous agents with Pareto losses with different scales, and, in Section \ref{sec:beyond}, Pareto losses with tail index in $(1/2,1)$.

\subsection*{Notation}
Throughout, $F$ is a distribution on $[0,\infty)$ with tail $\overline{F}(x) = 1 - F(x)$, and $X, X_1, X_2, \ldots$ are independent random variables with distribution $F$. We write $S_0 = 0$ and $S_k = X_1 + \ldots + X_k$, $k \ge 1$. For a random variable $M$ with values in $\{0, 1, 2, \ldots\}$, independent of $(X_i)$, we write $S_M = \sum_{i=1}^M X_i$ for the corresponding compound sum.

For $x \ge 0$, let
$$
N(x) = \#\{k \ge 1 : S_k \le x\}
$$
be the number of renewals up to time $x$, so that $\{N(x) = k\} = \{S_k \le x < S_{k+1}\}$ and $\{S_k > x\} = \{N(x) \le k-1\}$. For random variables $Y, Y'$, we write $Y \le_{st} Y'$ if $\Prob(Y > x) \le \Prob(Y' > x)$ for all $x$, $Y \le_{icv} Y'$ if $\E u(Y) \le \E u(Y')$ for all increasing concave functions $u$, and $Y \le_{cx} Y'$ if $\E u(Y) \le \E u(Y')$ for all convex functions $u$ for which the expectations exist; see \cite{SS07}. 

For $\beta \in (0,1)$, $\Var_\beta(Y) = \inf\{x \in \mathbb{R} : \Prob(Y > x) \le \beta\}$ denotes the value-at-risk at level $\beta$.

\section{The class \texorpdfstring{$\mathcal{S}_2$}{S2}} \label{sec:class}

In this Section, we introduce the new class of distributions, $\mathcal{S}_2$, and discuss some of its important properties.

\begin{definition} \label{def:S2}
A distribution $F$ on $[0,\infty)$ belongs to the class $\mathcal{S}_2$ if
$$
\Prob(X_1 + X_2 > x) \le 2 \overline{F}(x) \qquad \text{for all } x \ge 0.
$$
\end{definition}

\begin{theorem} \label{thm:equiv}
For a distribution $F$ on $[0,\infty)$, the following are equivalent:
\begin{itemize}
\item[(a)] $F \in \mathcal{S}_2$;
\item[(b)] for every $x \ge 0$, the function $k \mapsto \Prob(N(x) = k)$ is non-increasing on $\{0, 1, 2, \ldots\}$;
\item[(c)] for every $x \ge 0$, the function $k \mapsto \Prob(S_k > x)$ is concave on $\{0, 1, 2, \ldots\}$;
\item[(d)] $S_M \le_{st} S_{M'}$ for all $M, M'$ with values in $\{0, 1, 2, \ldots\}$, independent of $(X_i)$, such that $M \le_{icv} M'$;
\item[(e)] $S_M \le_{st} X$ for every $M$ with values in $\{0, 1, 2, \ldots\}$, independent of $(X_i)$, such that $\E(M) = 1$;
\item[(f)] $\Prob(S_M > x) \le \E(M)\, \overline{F}(x)$ for all $x \ge 0$ and every $M$ with values in $\{0, 1, 2, \ldots\}$ and finite mean, independent of $(X_i)$.
\end{itemize}
In particular, if $F \in \mathcal{S}_2$, then $\Prob(S_k > x) \le k \overline{F}(x)$ for all $k \ge 1$ and $x \ge 0$. If, moreover, the inequality in Definition \ref{def:S2} is strict for all $x \ge 0$, then $\Prob(S_k > x) < k \overline{F}(x)$ for all $k \ge 2$ and $x \ge 0$, and the inequality in (f) is strict for all $x \ge 0$ whenever $\Prob(M \ge 2) > 0$.
\end{theorem}

\begin{proof}
(a) $\Rightarrow$ (b). Let $h(y) = \Prob(X_1 \le y < X_1 + X_2) = \Prob(X_1 + X_2 > y) - \overline{F}(y)$ for $y \ge 0$, so that (a) reads $h \le \overline{F}$. As $S_k$ is independent of $(X_{k+1}, X_{k+2})$, conditioning on $S_k$ gives
$$
\Prob(N(x) = k) = \E\left[\overline{F}(x - S_k);\ S_k \le x\right], \qquad \Prob(N(x) = k+1) = \E\left[h(x - S_k);\ S_k \le x\right],
$$
so that $\Prob(N(x) = k+1) \le \Prob(N(x) = k)$.

(b) $\Leftrightarrow$ (c). Let $g_x(k) = \Prob(S_k > x) = \Prob(N(x) \le k-1)$, so that $g_x(0) = 0$ and $g_x(k+1) - g_x(k) = \Prob(N(x) = k)$. Concavity of $g_x$ is equivalent to these increments being non-increasing.

(c) $\Rightarrow$ (d). For $x \ge 0$, $g_x$ is non-decreasing and concave on $\{0, 1, 2, \ldots\}$, and so is its piecewise linear extension to $[0, \infty)$. Hence $\Prob(S_M > x) = \E g_x(M) \le \E g_x(M') = \Prob(S_{M'} > x)$ if $M \le_{icv} M'$. For $x < 0$ both probabilities equal $1$.

(d) $\Rightarrow$ (e). If $\E(M) = 1$, then $\E u(M) \le u(\E M) = u(1)$ for every concave $u$ by Jensen's inequality, i.e. $M \le_{icv} 1$, and $S_1 = X_1$.

(e) $\Rightarrow$ (a). Take $M$ with $\Prob(M = 0) = \Prob(M = 2) = 1/2$.

(c) $\Rightarrow$ (f). As $g_x$ is concave with $g_x(0) = 0$, $g_x(k) \le k\, g_x(1) = k \overline{F}(x)$, so that $\Prob(S_M > x) = \E g_x(M) \le \E(M)\, \overline{F}(x)$.

(f) $\Rightarrow$ (a). Take $M = 2$.

Finally, if $h < \overline{F}$ on $[0,\infty)$, then $\Prob(N(x) = 1) = h(x) < \overline{F}(x) = \Prob(N(x) = 0)$ for every $x \ge 0$, and, by (b), $g_x(k) = \overline{F}(x) + \sum_{l=1}^{k-1} \Prob(N(x) = l) < k \overline{F}(x)$ for $k \ge 2$. Hence $\Prob(S_M > x) = \E g_x(M) < \E(M)\, \overline{F}(x)$ whenever $\Prob(M \ge 2) > 0$.
\end{proof}

\begin{remark} \label{rem:interpretation}
In insurance terms, Theorem \ref{thm:equiv}(e) states that, for claims with a distribution in $\mathcal{S}_2$, a random number of claims with mean one is stochastically smaller than a single claim, and (d) states that, for a given mean, more variable claim numbers lead to stochastically smaller aggregate claims: if $\E(M) = \E(M')$ and $M' \le_{cx} M$, then $M \le_{icv} M'$, and hence $S_M \le_{st} S_{M'}$. This is in sharp contrast with the finite-mean case; see Proposition \ref{prop:finite_mean} below. Compound sums also play a central role in \cite{CHSZ25}, where, for compound Poisson losses, the stochastic dominance of more balanced linear combinations is shown to be equivalent to the inverted concavity of the claim-size distribution.
\end{remark}

The class $\mathcal{S}_2$ contains, in particular, the Pareto distributions with tail index at most $1/2$ (for this, and other sufficient conditions, see Section \ref{sec:sufficient}), and all its non-degenerate members satisfy $\E\sqrt{X} = \infty$ and, in particular, have infinite mean (see Section \ref{sec:necessary} for this and other necessary conditions). We first turn to the application to risk sharing.

\section{One pays for all: risk sharing among homogeneous agents} \label{sec:iid}

Consider $n \ge 2$ agents, where agent $i$ faces the loss $X_i$, and $X_1, \ldots, X_n$ are independent with the same continuous distribution $F$ on $[0,\infty)$, so that, almost surely, the losses are distinct. Let $T = \sum_{i=1}^n X_i$ be the aggregate loss and $J$ the index of the largest loss. Under the {\em one-pays-for-all} arrangement, agent $j$ pays
$$
Y_j = T\, {\bf 1}(J = j).
$$

\subsection{Stochastic dominance}

\begin{lemma} \label{lem:reduction}
For every $j$, $Y_j$ has the same distribution as the compound sum $S_M$, where $M$ is independent of $(X_i)$ with $\Prob(M = n) = 1/n$ and $\Prob(M = 0) = 1 - 1/n$. Equivalently, $\Prob(Y_j > x) = \Prob(S_n > x)/n$ for all $x \ge 0$.
\end{lemma}

\begin{proof}
As $(X_1, \ldots, X_n)$ is exchangeable, the events $\{J = i, \ T > x\}$, $i = 1, \ldots, n$, have the same probability and form a partition of the set $\{T > x\}$.
\end{proof}

The proof only uses the fact that, given the unordered values of the losses, the paying agent is equally likely to be any agent. The marginal distributions of the payments, and therefore all results of this subsection, are thus the same if the agent with the smallest loss pays, or if the paying agent is chosen uniformly at random, independently of the losses.

\begin{theorem} \label{thm:dominance}
\begin{itemize}
\item[(a)] $Y_j \le_{st} X_j$ for every $j$ if and only if $\Prob(S_n > x) \le n \overline{F}(x)$ for all $x \ge 0$. In particular, this holds if $F \in \mathcal{S}_2$, with $\Prob(Y_j > x) < \Prob(X_j > x)$ for all $x \ge 0$ if $F$ belongs to the class $\mathcal{A} \subseteq \mathcal{S}_2$ of Section \ref{sec:sufficient} and is not concentrated at $0$.
\item[(b)] For $n = 2$, $Y_j \le_{st} X_j$ for every $j$ if and only if $F \in \mathcal{S}_2$.
\item[(c)] If $F \in \mathcal{S}_2$, then, for every $x$, $\Prob(Y_j > x)$ is non-increasing in the number $n$ of agents.
\item[(d)] For $\beta \in (0,1)$, $\Var_\beta(Y_j) = 0$ if $\beta \ge 1/n$ and $\Var_\beta(Y_j) = \Var_{n\beta}(S_n)$ if $\beta < 1/n$. Under the condition in (a), $\Var_\beta(Y_j) \le \Var_\beta(X_j)$ for all $\beta \in (0,1)$.
\end{itemize}
\end{theorem}

\begin{proof}
(a) and (b) follow from Lemma \ref{lem:reduction}, Theorem \ref{thm:equiv} and Theorem \ref{thm:A_in_S2}. For (c), let $M_n$ take the value $n$ with probability $1/n$ and $0$ otherwise. For $t \ge 0$, $\E(M_n - t)^+ = (1 - t/n)^+$ is non-decreasing in $n$, and $\E(M_n) = 1$, so that $M_n \le_{cx} M_{n+1}$ and hence $M_{n+1} \le_{icv} M_n$. By Lemma \ref{lem:reduction} and Theorem \ref{thm:equiv}(d), $\Prob(Y_j > x) = \Prob(S_{M_n} > x)$ is non-increasing in $n$.

(d) By Lemma \ref{lem:reduction}, $\Prob(Y_j > 0) \le 1/n$, so that $\Var_\beta(Y_j) = 0$ for $\beta \ge 1/n$, and $\Var_\beta(Y_j) = \inf\{x : \Prob(S_n > x) \le n\beta\}$ otherwise. If $\Prob(S_n > x) \le n\overline{F}(x)$ for all $x \ge 0$, the latter is at most $\inf\{x : \overline{F}(x) \le \beta\} = \Var_\beta(X_j)$.
\end{proof}

The situation is entirely different for losses with finite mean.

\begin{proposition} \label{prop:finite_mean}
Let $F$ be a distribution on $[0,\infty)$ with finite mean, not concentrated at $0$. Then $X \le_{cx} S_M$ for every $M$ with values in $\{0, 1, 2, \ldots\}$, independent of $(X_i)$, such that $\E(M) = 1$. In particular, $X_j \le_{cx} Y_j$ for every $j$.
\end{proposition}

\begin{proof}
As $\E(S_M) = \E(M)\E(X) = \E(X)$, it suffices to show that $\E(S_M - t)^+ \ge \E(X - t)^+$ for all $t \ge 0$; for $t < 0$ both sides equal $\E(X) - t$. For $t \ge 0$, the function $(\cdot - t)^+$ is convex and vanishes at $0$, hence superadditive on $[0,\infty)$, so that $\E(S_k - t)^+ \ge k\, \E(X - t)^+$, and averaging over $M$ gives the first claim. The second claim follows from Lemma \ref{lem:reduction}.
\end{proof}

\begin{remark}
Theorem \ref{thm:dominance} shows that, if $F \in \mathcal{S}_2$, every agent prefers the arrangement to no risk sharing under every criterion that is monotone with respect to first-order stochastic dominance, such as expected utility with an increasing utility function, any distortion risk measure, and the value-at-risk at every level. Moreover, part (c) implies that the risk-sharing arrangement becomes more beneficial, simultaneously for everyone, when the size of the pool increases.

There is no contradiction with the identity $\sum_j Y_j = \sum_j X_j$, as every non-degenerate $F \in \mathcal{S}_2$ has infinite mean by Proposition \ref{prop:basic}(b) below. If $F$ had a finite mean, then $Y_j \le_{st} X_j$ for all $j$ would force $Y_j$ and $X_j$ to have the same distribution; in fact, by Proposition \ref{prop:finite_mean}, $X_j \le_{cx} Y_j$ in that case, so that every risk-averse agent then prefers no risk sharing. Note also the contrast with proportional risk sharing which, for Pareto losses with infinite mean, makes every agent worse off \cite{CEW}.
\end{remark}

\subsection{Numerical illustration} \label{sec:numerics}

We illustrate Theorem \ref{thm:dominance} for Pareto losses $\overline{F}(x) = \min\left(1, (x/m)^{-\alpha}\right)$ with $\alpha \in \{0.3, 0.45\}$, for pools of $n \in \{2, 5, 10, 20\}$ agents, and compare the one-pays-for-all arrangement with proportional risk sharing, under which every agent pays $T/n$. By Theorem \ref{thm:dominance}(d), $\Var_\beta(Y_j) = \Var_{n\beta}(S_n)$ for $\beta < 1/n$ and $\Var_\beta(Y_j) = 0$ for $\beta \ge 1/n$, while $\Var_\beta(T/n) = \Var_\beta(S_n)/n$ and $\Var_\beta(X_j) = m \beta^{-1/\alpha}$. All ratios below do not depend on the scale $m$.

The tail of $S_n$ was computed by conditional Monte Carlo, using the identity
$$
\Prob(S_n > x) = n\, \Prob(Y_n > x) = n\, \E\left[\overline{F}\left(\max\left(M_{n-1},\ x - S_{n-1}\right)\right)\right], \qquad M_{n-1} = \max_{i \le n-1} X_i,
$$
which follows from Lemma \ref{lem:reduction}, as $Y_n > x$ if and only if $X_n > \max(M_{n-1}, x - S_{n-1})$. This is the estimator of Asmussen and Kroese \cite{AK06}, which is very accurate for heavy-tailed sums. With $3 \cdot 10^6$ samples, the relative standard error of the estimated tail probabilities was below $3 \cdot 10^{-4}$ in all cases, and, for $n = 2$, the results agree with an exact computation based on Lemma \ref{lem:decomp_alpha}(a), which holds for all $\alpha \in (0,1)$.

\begin{table}[ht]
\centering
\begin{tabular}{c|cc|cc|cc|cc}
& \multicolumn{2}{c|}{$n = 2$} & \multicolumn{2}{c|}{$n = 5$} & \multicolumn{2}{c|}{$n = 10$} & \multicolumn{2}{c}{$n = 20$} \\
$\beta$ & prop. & OPFA & prop. & OPFA & prop. & OPFA & prop. & OPFA \\
\hline
\multicolumn{9}{c}{$\alpha = 0.3$} \\
\hline
$5\%$ & $4.88$ & $6.3\%$ & $40.6$ & $24.6\%$ & $203$ & $52.7\%$ & $1021$ & $100\%$ \\
$1\%$ & $5.01$ & $1.3\%$ & $42.3$ & $5.0\%$ & $213$ & $11.3\%$ & $1073$ & $23.3\%$ \\
$0.5\%$ & $5.02$ & $0.63\%$ & $42.5$ & $2.5\%$ & $214$ & $5.7\%$ & $1079$ & $11.9\%$ \\
$0.1\%$ & $5.04$ & $0.13\%$ & $42.7$ & $0.50\%$ & $215$ & $1.1\%$ & $1084$ & $2.4\%$ \\
\hline
\multicolumn{9}{c}{$\alpha = 0.45$} \\
\hline
$5\%$ & $2.32$ & $1.6\%$ & $7.06$ & $7.8\%$ & $16.4$ & $22.7\%$ & $38.3$ & $100\%$ \\
$1\%$ & $2.33$ & $0.31\%$ & $7.13$ & $1.2\%$ & $16.6$ & $3.0\%$ & $38.8$ & $7.2\%$ \\
$0.5\%$ & $2.33$ & $0.15\%$ & $7.14$ & $0.60\%$ & $16.7$ & $1.4\%$ & $38.9$ & $3.2\%$ \\
$0.1\%$ & $2.33$ & $0.03\%$ & $7.15$ & $0.12\%$ & $16.7$ & $0.27\%$ & $38.9$ & $0.60\%$
\end{tabular}
\caption{Pareto losses with tail index $\alpha$. Columns ``prop.'': the factor $\Var_\beta(T/n)/\Var_\beta(X_j)$ by which proportional risk sharing increases the value-at-risk of every agent. Columns ``OPFA'': the relative reduction $1 - \Var_\beta(Y_j)/\Var_\beta(X_j)$ of the value-at-risk of every agent under the one-pays-for-all arrangement.}
\label{tab:illustration}
\end{table}

Table \ref{tab:illustration} shows three features. First, proportional risk sharing is very costly for such losses: it multiplies the value-at-risk of every agent by a factor close to $n^{1/\alpha - 1}$, which is the limit of $\Var_\beta(S_n)/(n \Var_\beta(X_j))$ as $\beta \to 0$, as $\Prob(S_n > x) \sim n \overline{F}(x)$. Second, the one-pays-for-all arrangement reduces the value-at-risk of every agent at every level, and the reduction increases with the size of the pool, in line with Theorem \ref{thm:dominance}(c). For levels $\beta \ge 1/n$, the reduction is $100\%$, as every agent then pays nothing with probability $1 - 1/n \ge 1 - \beta$. Third, the reduction is largest at moderate levels and decreases at extreme levels. This is to be expected: at extreme levels, the aggregate loss exceeds a high threshold essentially only when one individual loss does, in which case the agent with this loss pays roughly his or her own loss under both arrangements, so that the benefit comes from the comparatively rare situations in which several moderately large losses occur together. The reduction is also larger for smaller tail indices, i.e. for heavier tails, for which the largest loss dominates the aggregate loss more strongly. For instance, for $\alpha = 0.3$ and a pool of $20$ agents, the value-at-risk at level $1\%$, which can be interpreted as a capital requirement, is reduced by about $23\%$, whereas proportional risk sharing would multiply it by about $1000$.

\subsection{Fairness}

By Lemma \ref{lem:reduction}, the marginal distribution of each agent's payment does not depend on whether the agent with the largest loss, the agent with the smallest loss, or a randomly selected agent pays the aggregate loss. A fairness requirement must therefore concern the realised outcome. We call an {\em allocation} any random vector $(Y'_1, \ldots, Y'_n)$ with $Y'_j \ge 0$ and $\sum_j Y'_j = T$.

\begin{definition} \label{def:downward}
An allocation $(Y'_1, \ldots, Y'_n)$ has {\em downward transfers only} if there exist random variables $\theta_{ji} \ge 0$ with $\sum_j \theta_{ji} = 1$ for all $i$ such that, almost surely, $Y'_j = \sum_i \theta_{ji} X_i$ for all $j$ and $\theta_{ji} = 0$ whenever $X_i > X_j$.
\end{definition}

The condition requires that no agent ever pays towards a loss larger than his or her own. We call a {\em one-payer allocation} an allocation of the form $Y'_j = T\, {\bf 1}(K = j)$ for some random index $K$.

\begin{proposition} \label{prop:fair}
For a one-payer allocation with payer $K$, the following are equivalent: (a) the allocation has downward transfers only; (b) the allocation is order-preserving, i.e. $X_i > X_l$ implies $Y'_i \ge Y'_l$ almost surely; (c) $K = J$ almost surely. Moreover, $\sum_j |Y'_j - X_j| = 2(T - X_K) \ge 2(T - \max_i X_i)$, with equality almost surely if and only if $K = J$ almost surely.
\end{proposition}

\begin{proof}
(c) $\Rightarrow$ (a): take $\theta_{Ji} = 1$ for all $i$. (a) $\Rightarrow$ (c): for $j \ne K$, $0 = Y'_j = \sum_i \theta_{ji} X_i$ forces $\theta_{ji} = 0$ whenever $X_i > 0$; in particular $\theta_{KJ} = 1$, so that $X_J \le X_K$, i.e. $K = J$. (c) $\Rightarrow$ (b) is clear. (b) $\Rightarrow$ (c): on $\{K \ne J\}$, $X_J > X_K$ while $Y'_J = 0 < T = Y'_K$. Finally, $|Y'_K - X_K| = T - X_K$ and $|Y'_j - X_j| = X_j$ for $j \ne K$.
\end{proof}

For very heavy tails, the paying agent under the largest-loss rule pays his or her own loss plus a modest surcharge, as the following result illustrates for two agents.

\begin{proposition} \label{prop:surcharge}
Let $n = 2$ and let $R = (T - X_K)/X_K$ be the relative surcharge paid by the paying agent $K$.
\begin{itemize}
\item[(a)] If $K = J$, then $R = \min(X_1, X_2)/\max(X_1, X_2) \le 1$. For the Pareto distribution with tail index $\alpha$, $R$ has the distribution of $U^{1/\alpha}$, where $U$ is uniformly distributed on $(0,1)$, so that $\E(R) = \alpha/(1+\alpha)$ and the median of $R$ is $2^{-1/\alpha}$.
\item[(b)] If $F \in \mathcal{S}_2$ and $K$ is the agent with the smaller loss, or $K$ is selected uniformly at random independently of the losses, then $\E(R) = \infty$.
\end{itemize}
\end{proposition}

\begin{proof}
(a) For the Pareto distribution with tail index $\alpha$ and scale $m$, we may write $X_i = m V_i^{-1/\alpha}$, where $V_1, V_2$ are independent and uniformly distributed on $(0,1]$. Then $R = W^{1/\alpha}$ with $W = \min(V_1, V_2)/\max(V_1, V_2)$, and $\Prob(W > r) = 2\int_0^1 \int_{rv}^v du\, dv = 1 - r$ for $r \in (0,1)$.

(b) If the agent with the smaller loss pays, $R = \max(X_1,X_2)/\min(X_1,X_2) \ge X_1/X_2$, and $\E(X_1/X_2) = \E(X_1)\, \E(1/X_2) = \infty$, as $\E(X_1) = \infty$ by Proposition \ref{prop:basic}(b). Under random selection, $R$ equals this ratio with probability $1/2$.
\end{proof}

For instance, for $\alpha = 0.3$, the agent with the largest loss pays on average about $23\%$ more than his or her own loss, and less than $10\%$ more half of the time, whereas, under the smallest-loss rule, the paying agent pays more than $11$ times his or her own loss half of the time.

\subsection{Optimality among whole-loss assignments}

We finally compare the arrangement with all rules that assign every loss entirely to one agent, without looking at the sizes of the losses.

\begin{definition} \label{def:assignment}
A {\em whole-loss assignment rule} is a random vector $(K_1, \ldots, K_n)$ with values in $\{1, \ldots, n\}^n$, independent of $(X_1, \ldots, X_n)$, such that the loss of agent $i$ is paid by agent $K_i$. Agent $j$ then pays $Y'_j = \sum_i X_i\, {\bf 1}(K_i = j)$, and $M'_j = \#\{i : K_i = j\}$ is the number of losses paid by agent $j$. The rule is {\em symmetric} if $(M'_1, \ldots, M'_n)$ is exchangeable.
\end{definition}

No risk sharing ($K_i = i$), the rule under which a randomly selected agent pays all losses, and the rule under which every loss is paid by an independently and uniformly selected agent are symmetric whole-loss assignment rules.

\begin{proposition} \label{prop:assign}
Let $F \in \mathcal{S}_2$. Then, for every symmetric whole-loss assignment rule and every $j$, $Y_j \le_{st} Y'_j$.
\end{proposition}

\begin{proof}
Conditionally on $(K_1, \ldots, K_n)$, $Y'_j$ is a sum of $M'_j$ independent random variables with distribution $F$, so that $Y'_j$ has the distribution of $S_{M'_j}$ with $M'_j$ independent of $(X_i)$. By Lemma \ref{lem:reduction}, $Y_j$ has the distribution of $S_M$, with $\Prob(M = n) = 1/n = 1 - \Prob(M = 0)$. As $\sum_j M'_j = n$ and $(M'_j)$ is exchangeable, $\E(M'_j) = 1 = \E(M)$. For $t \ge 0$, the function $\phi_t(m) = (m - t)^+$ is convex with $\phi_t(0) = 0$, hence superadditive on $[0,\infty)$, so that $\sum_j \phi_t(M'_j) \le \phi_t(n)$ and, by exchangeability, $\E \phi_t(M'_j) \le \phi_t(n)/n = \E \phi_t(M)$. For $t < 0$, $\E \phi_t(M'_j) = 1 - t = \E \phi_t(M)$. Hence $M'_j \le_{cx} M$, and therefore $M \le_{icv} M'_j$, as the two means coincide. Theorem \ref{thm:equiv}(d) gives $S_M \le_{st} S_{M'_j}$.
\end{proof}

The largest-loss rule is not itself a whole-loss assignment rule in the sense of Definition \ref{def:assignment}, as the paying agent depends on the sizes of the losses, but it has the same marginal distributions as the rule under which a randomly selected agent pays all losses. Among the one-payer rules, which are optimal in the sense of Proposition \ref{prop:assign}, the fairness requirement of Proposition \ref{prop:fair} singles out the largest-loss rule. Taking $K_i = i$, Proposition \ref{prop:assign} contains Theorem \ref{thm:dominance}(a) for $F \in \mathcal{S}_2$.

\section{Sufficient conditions} \label{sec:sufficient}

In this Section, we provide some sufficient conditions for a distribution to belong to class $\mathcal{S}_2$. These conditions show that the class is rather large and contains some well-known distributions, including Pareto with a tail index not exceeding $1/2$.

\subsection{Pareto distributions with tail index \texorpdfstring{$1/2$}{1/2}}

We present here two auxiliary lemmas valid for Pareto distributions with tail index $1/2$ which we rely on in the sequel. Lemma \ref{lem:pareto_two} below implies, in particular, that the Pareto distribution with tail index $1/2$ belongs to the class $\mathcal{S}_2$. We will show later that $1/2$ is the largest tail index possible for a Pareto random variable to belong to $\mathcal{S}_2$. We will however demonstrate that many transformations of Pareto$(1/2)$ random variables belong to the class.

Throughout, $\Pi, \Pi', \Pi_1, \Pi_2, \ldots$ denote independent random variables with the Pareto distribution with tail index $1/2$ and scale $1$, i.e. $\Prob(\Pi > y) = \min\left(1, y^{-1/2}\right)$ for $y > 0$. For $\alpha > 0$, consider the region
$$
R_\alpha = \left\{w \in [1, \infty)^2 : w_1^{-1/\alpha} + w_2^{-1/\alpha} > 1\right\},
$$
and denote by $A(\alpha) \in (0, \infty]$ its area.

\begin{lemma} \label{lem:area}
The function $A$ is finite and strictly increasing on $(0,1)$, $A(\alpha) = \infty$ for $\alpha \ge 1$, and $A(1/2) = 1$. Moreover,
$$
A(\alpha) = \int_1^\infty \left[\left(1 - w^{-1/\alpha}\right)^{-\alpha} - 1\right] dw.
$$
\end{lemma}

\begin{proof}
For $w_1 > 1$, the section of $R_\alpha$ at $w_1$ is $\{w_2 \in [1, (1 - w_1^{-1/\alpha})^{-\alpha})\}$, which gives the formula. For $w > 1$, $w^{-1/\alpha}$ is strictly increasing in $\alpha$, so that $R_\alpha$ increases with $\alpha$, and the difference between two such regions has positive area. The integrand behaves like $((w-1)/\alpha)^{-\alpha}$ as $w \downarrow 1$ and like $\alpha w^{-1/\alpha}$ as $w \to \infty$; both are integrable if and only if $\alpha < 1$. Finally, for $\alpha = 1/2$,
\[
A(1/2) = \int_1^\infty \left(\frac{w}{\sqrt{w^2 - 1}} - 1\right) dw = \lim_{T \to \infty} \Big[\sqrt{w^2 - 1} - w\Big]_1^T = \lim_{T \to \infty} \left(1 - \frac{1}{\sqrt{T^2 - 1} + T}\right) = 1. \qedhere
\]
\end{proof}

\begin{lemma} \label{lem:pareto_two}
For all $a, b, y > 0$, $\Prob(a \Pi_1 + b \Pi_2 > y) < \sqrt{a/y} + \sqrt{b/y}$.
\end{lemma}

\begin{proof}
If $y < \max(a,b)$, the RHS exceeds $1$. Assume that $y \ge \max(a,b)$, and let $s = \sqrt{a/y} = \Prob(a\Pi_1 > y)$ and $t = \sqrt{b/y} = \Prob(b \Pi_2 > y)$, both in $(0,1]$. The event $\{a \Pi_1 + b \Pi_2 > y\}$ is the disjoint union of $\{a \Pi_1 > y\} \cup \{b \Pi_2 > y\}$ and $E = \{a \Pi_1 \le y, \ b \Pi_2 \le y, \ a \Pi_1 + b \Pi_2 > y\}$, so that
$$
\Prob(a \Pi_1 + b \Pi_2 > y) = s + t - st + \Prob(E).
$$
The random variables $V_i = \Pi_i^{-1/2}$ are independent and uniformly distributed on $(0,1]$, and $a \Pi_1 = y (s/V_1)^2$, $b \Pi_2 = y (t/V_2)^2$. Hence $a \Pi_1 \le y$ if and only if $V_1 \ge s$, and similarly for $V_2$. The change of variables $V_1 = s w_1$, $V_2 = t w_2$, with Jacobian $st$, gives
$$
\Prob(E) = st \cdot \left|R_{1/2} \cap \left([1, 1/s] \times [1, 1/t]\right)\right| < st \cdot A(1/2) = st,
$$
where the inequality is strict as $R_{1/2} \setminus \left([1, 1/s] \times [1, 1/t]\right)$ contains the set $\{w_1 > 1/s, \ 1 \le w_2 < w_1/\sqrt{w_1^2 - 1}\}$ of positive area. Hence $\Prob(a \Pi_1 + b \Pi_2 > y) < s + t$.
\end{proof}

\subsection{Subadditivity and star-shapedness}

For a distribution $F$ on $[0,\infty)$, let
$$
\psi_F(x) = \frac{1}{\overline{F}(x)^2}, \qquad x \ge 0,
$$
with the convention $1/0 = \infty$.

\begin{definition} \label{def:A}
A distribution $F$ on $[0,\infty)$ belongs to the class $\mathcal{A}$ if $\psi_F$ is subadditive, i.e. $\psi_F(x+y) \le \psi_F(x) + \psi_F(y)$ for all $x, y \ge 0$. It belongs to the class $\mathcal{A}_0$ if $x \mapsto \sqrt{x}\, \overline{F}(x)$ is non-decreasing on $(0,\infty)$.
\end{definition}

In this section, we will show that $\mathcal{A}_0 \subseteq \mathcal{A} \subseteq \mathcal{S}_2$.

\begin{lemma} \label{lem:repr}
Let $F$ be a distribution on $[0,\infty)$ not concentrated at $0$.
\begin{itemize}
\item[(i)] If $F \in \mathcal{A}$, then $\psi_F$ is finite, non-decreasing and right-continuous, $\psi_F \ge 1$ and $\psi_F(z) \to \infty$ as $z \to \infty$. The function $h(y) = \inf\{z \ge 0 : \psi_F(z) \ge y\}$, $y \ge 1$, is non-decreasing and superadditive on $[1,\infty)$, $h(\Pi)$ has distribution $F$, and, for $y \ge 1$ and $z \ge 0$,
\begin{equation} \label{eq:inverse}
h(y) \le z \quad \text{if and only if} \quad y \le \psi_F(z).
\end{equation}
Moreover, for all $k \ge 1$, $y_1, \ldots, y_k \ge 1$ and $x \ge 0$,
\begin{equation} \label{eq:key_impl}
\sum_{i=1}^k h(y_i) > x \quad \Longrightarrow \quad \sum_{i=1}^k y_i > \psi_F(x).
\end{equation}
\item[(ii)] Conversely, if $F$ is the distribution of $h(\Pi)$ for some non-decreasing function $h : [1, \infty) \to [0, \infty)$ with $h(a) + h(b) \le h(a+b)$ for all $a, b \ge 1$, then $F \in \mathcal{A}$.
\end{itemize}
Thus $\mathcal{A}$ consists exactly of the distributions of non-decreasing superadditive transformations of $\Pi$.
\end{lemma}

\begin{proof}
(i) Write $\psi = \psi_F$, which is non-decreasing, right-continuous and at least $1$. If $\psi(x_0) = \infty$ for some $x_0 > 0$, subadditivity gives $\psi(x_0 2^{-l}) = \infty$ for all $l$, so that $F$ is concentrated at $0$. Hence $\psi$ is finite, and $\psi(z) \to \infty$ as $\overline{F}(z) \to 0$. For $y \ge 1$, the set $\{z \ge 0 : \psi(z) \ge y\}$ is therefore a closed half-line $[h(y), \infty)$, which proves \eqref{eq:inverse} and that $h$ is non-decreasing. By \eqref{eq:inverse}, $\Prob(h(\Pi) \le z) = \Prob(\Pi \le \psi(z)) = 1 - \psi(z)^{-1/2} = 1 - \overline{F}(z)$ for $z \ge 0$.

To prove \eqref{eq:key_impl}, let $a_i = h(y_i)$ with $\sum_i a_i > x$. By \eqref{eq:inverse}, $\psi(z) < y_i$ for every $z < a_i$. Let $I_+ = \{i : a_i > 0\}$ and choose $\varepsilon \in (0, \min_{i \in I_+} a_i)$ with $\sum_{i \in I_+} (a_i - \varepsilon) > x$. By monotonicity and subadditivity of $\psi$,
$$
\psi(x) \le \psi\Big(\sum_{i \in I_+} (a_i - \varepsilon)\Big) \le \sum_{i \in I_+} \psi(a_i - \varepsilon) < \sum_{i \in I_+} y_i \le \sum_{i=1}^k y_i.
$$
In particular, if $h(y_1) + h(y_2) > x$, then $y_1 + y_2 > \psi(x)$, i.e. $h(y_1 + y_2) > x$ by \eqref{eq:inverse}; as $x < h(y_1) + h(y_2)$ is arbitrary, $h$ is superadditive.

(ii) For $z \ge 0$, let $\eta(z) = \sup\{y \ge 1 : h(y) \le z\} \in [1, \infty]$, with $\sup \emptyset = 1$. As $h$ is non-decreasing, $h(y) \le z$ for $1 \le y < \eta(z)$ and $h(y) > z$ for $y > \eta(z)$, so that $\overline{F}(z) = \Prob(\Pi > \eta(z)) = \eta(z)^{-1/2}$, i.e. $\psi_F = \eta$. Let $z_1, z_2 \ge 0$ with $\eta(z_1), \eta(z_2) < \infty$, and let $y > \eta(z_1) + \eta(z_2)$. Writing $y = a + b$ with $a > \eta(z_1)$ and $b > \eta(z_2)$, we obtain $h(y) \ge h(a) + h(b) > z_1 + z_2$. Hence $\eta(z_1 + z_2) \le \eta(z_1) + \eta(z_2)$.
\end{proof}

\begin{theorem} \label{thm:A_in_S2}
Let $F \in \mathcal{A}$ be not concentrated at $0$. Then $\Prob(X_1 + X_2 > x) < 2 \overline{F}(x)$ for all $x \ge 0$. In particular, $\mathcal{A} \subseteq \mathcal{S}_2$, and all conclusions of Theorem \ref{thm:equiv} hold for $F$, with the strict inequalities stated there.
\end{theorem}

\begin{proof}
By Lemma \ref{lem:repr}, $(X_1, X_2)$ has the same distribution as $(h(\Pi_1), h(\Pi_2))$, and by \eqref{eq:key_impl} and Lemma \ref{lem:pareto_two} with $y = \psi_F(x) \in [1, \infty)$,
\[
\Prob(X_1 + X_2 > x) \le \Prob\left(\Pi_1 + \Pi_2 > \psi_F(x)\right) < 2\, \psi_F(x)^{-1/2} = 2 \overline{F}(x). \qedhere
\]
\end{proof}

\begin{proposition} \label{prop:A0}
\begin{itemize}
\item[(a)] $\mathcal{A}_0 \subseteq \mathcal{A}$.
\item[(b)] $\mathcal{A}_0$ is closed under mixtures, under scaling, and under transformations $X \mapsto g(X)$ with $g : [0,\infty) \to [0,\infty)$ continuous, strictly increasing and such that $g(u)/u$ is non-decreasing. $\mathcal{A}$ is closed under scaling and under transformations $X \mapsto g(X)$ with $g$ non-decreasing and superadditive.
\end{itemize}
\end{proposition}

\begin{proof}
(a) If $\sqrt{x}\, \overline{F}(x)$ is non-decreasing, then $\psi_F(x)/x = \left(\sqrt{x}\, \overline{F}(x)\right)^{-2}$ is non-increasing on $(0,\infty)$, and, for $x, y > 0$,
$$
\psi_F(x + y) = \frac{x}{x+y}\, \psi_F(x+y) + \frac{y}{x+y}\, \psi_F(x+y) \le \psi_F(x) + \psi_F(y);
$$
the cases $x = 0$ or $y = 0$ are trivial as $\psi_F \ge 1$.

(b) The condition defining $\mathcal{A}_0$ is linear in $\overline{F}$, and $\sqrt{x}\, \overline{F}(x/c) = \sqrt{c}\, \sqrt{x/c}\, \overline{F}(x/c)$. For $g$ as in the statement, $\sqrt{x}\, \Prob(g(X) > x) = \sqrt{g(u)/u}\, \sqrt{u}\, \overline{F}(u)$ with $u = g^{-1}(x)$, which is non-decreasing in $x$. For $\mathcal{A}$, by Lemma \ref{lem:repr}, $g(X)$ has the distribution of $g(h(\Pi))$, and $g \circ h$ is non-decreasing and superadditive.

\end{proof}

\subsection{Conditions in terms of \texorpdfstring{$X^{-1/2}$}{X\textasciicircum(-1/2)}}

The conditions defining $\mathcal{A}_0$ and a stronger one can be expressed in terms of the distribution of $X^{-1/2}$, with the convention $0^{-1/2} = \infty$. Note that, if $X$ has the Pareto distribution with tail index $1/2$, then $X^{-1/2}$ is uniformly distributed.

\begin{proposition} \label{prop:inverse}
\begin{itemize}
\item[(a)] $F \in \mathcal{A}_0$ if and only if $v \mapsto \Prob(X^{-1/2} < v)/v$ is non-increasing on $(0,\infty)$.
\item[(b)] If $X^{-1/2}$ has a non-increasing density on $(0,\infty)$, i.e. a concave distribution function on $[0, \infty)$, then $F \in \mathcal{A}_0$.
\item[(c)] If $V$ is a non-negative random variable with a non-increasing density on $(0,\infty)$ and $r \ge 2$, then the distribution of $X = V^{-r}$ belongs to $\mathcal{A}_0$.
\end{itemize}
\end{proposition}

\begin{proof}
(a) For $x > 0$ and $v = x^{-1/2}$, $\sqrt{x}\, \overline{F}(x) = \Prob(X^{-1/2} < v)/v$, and $v$ is decreasing in $x$.

(b) A concave distribution function $G$ on $[0,\infty)$ with $G(0) = 0$ satisfies $G(\lambda v) \ge \lambda G(v)$ for $\lambda \in [0,1]$, i.e. $G(v)/v$ is non-increasing, and it is continuous, so that $\Prob(X^{-1/2} < v) = G(v)$.

(c) Here $X^{-1/2} = V^{c}$ with $c = r/2 \ge 1$, and, if $g$ is the density of $V$, the density of $V^c$ is $v \mapsto g(v^{1/c})\, c^{-1} v^{1/c - 1}$, which is a product of non-negative non-increasing functions. The claim follows from (b).
\end{proof}

The condition in (b) is strictly stronger than the one in (a): (a) only requires the concavity inequality $G(\lambda v) \ge \lambda G(v)$ along segments ending at the origin.

\subsection{Examples}

\begin{example}
By Proposition \ref{prop:inverse}(c), the following distributions belong to $\mathcal{A}_0$, and hence to $\mathcal{S}_2$:
\begin{itemize}
\item the Pareto distribution $\overline{F}(x) = \min\left(1, (x/m)^{-\alpha}\right)$ with $\alpha \le 1/2$ and $m > 0$, obtained from $V$ uniform on $(0, m^{-\alpha}]$ and $r = 1/\alpha$;
\item the Fr\'echet distribution $\overline{F}(x) = 1 - \exp\left(-(x/\sigma)^{-\alpha}\right)$ with $\alpha \le 1/2$ and $\sigma > 0$, obtained from $V$ exponential and $r = 1/\alpha$, and scaling;
\item the L\'evy distribution, i.e. the positive stable distribution with index $1/2$ \cite{ST94}, which is the distribution of $\sigma/Z^2$ for $Z$ standard normal, obtained from $V = |Z|/\sqrt{\sigma}$ and $r = 2$;
\item the distributions of $V^{-r}$, $r \ge 2$, for $V$ with a Gamma distribution with shape parameter at most $1$, or with a half-Cauchy distribution.
\end{itemize}
The log-Pareto distribution $\overline{F}(x) = 1/(1 + \log(1+x))$, which has a slowly varying tail, also belongs to $\mathcal{A}_0$: the derivative of $\sqrt{x}\, \overline{F}(x)$ has the sign of $f(x) = (1+x)(1 + \log(1+x)) - 2x$, and $f(0) = 1$, $f'(x) = \log(1+x) \ge 0$. By Proposition \ref{prop:A0}(b), mixtures of the distributions above, e.g. mixtures of Pareto distributions with tail indices at most $1/2$ and arbitrary scales, also belong to $\mathcal{A}_0$. For the L\'evy distribution, stability gives $X_1 + X_2 \stackrel{d}{=} 4X_1$, so that the inequality defining $\mathcal{S}_2$ reads $\overline{F}(x/4) \le 2\overline{F}(x)$, which is asymptotically an equality.
\end{example}

\section{Necessary conditions} \label{sec:necessary}

In this Section, we show that the class $\mathcal{S}_2$ only contains extremely heavy-tailed distributions, and that membership is not a property of the tail alone.

\begin{proposition} \label{prop:basic}
Let $F \in \mathcal{S}_2$ be not concentrated at $0$. Then:
\begin{itemize}
\item[(a)] $\overline{F}(x) > 0$ for all $x \ge 0$;
\item[(b)] $\E\min(X_1, X_2) = \infty$; in particular, $\E\sqrt{X} = \infty$ and $\E(X) = \infty$;
\item[(c)] for all $k \ge 2$ and $x \ge 0$,
$$
k\, \overline{F}(x) - \binom{k}{2} \overline{F}(x)^2 \le \Prob(X_1 + \ldots + X_k > x) \le k\, \overline{F}(x),
$$
so that, in particular, $F$ is subexponential.
\end{itemize}
\end{proposition}

\begin{proof}
(a) If $b = \sup\{x : \overline{F}(x) > 0\}$ were finite, then $b > 0$, $\overline{F}(b) = 0$ and $\Prob(X_1 + X_2 > b) \ge \overline{F}(b/2)^2 > 0 = 2 \overline{F}(b)$.

(b) For $x \ge 0$, let $D(x) = \Prob(\max(X_1, X_2) \le x < X_1 + X_2)$. As $\{X_1 + X_2 > x\}$ is the disjoint union of $\{\max(X_1, X_2) > x\}$ and $\{\max(X_1, X_2) \le x < X_1 + X_2\}$,
$$
\Prob(X_1 + X_2 > x) = 2\overline{F}(x) - \overline{F}(x)^2 + D(x),
$$
so that the inequality defining $\mathcal{S}_2$ reads $D(x) \le \overline{F}(x)^2$ for all $x \ge 0$. Both sides of this inequality have the same integral over $[0,\infty)$. Indeed, by Fubini's theorem,
$$
\int_0^\infty \overline{F}(x)^2\, dx = \int_0^\infty \Prob(\min(X_1, X_2) > x)\, dx = \E\min(X_1, X_2),
$$
and, as the interval $[\max(X_1,X_2), X_1 + X_2)$ has length $\min(X_1, X_2)$,
$$
\int_0^\infty D(x)\, dx = \E \int_0^\infty {\bf 1}\left(\max(X_1, X_2) \le x < X_1 + X_2\right) dx = \E\min(X_1, X_2).
$$
Assume that $\E\min(X_1, X_2) < \infty$. Then $\overline{F}^2 - D$ is non-negative with integral $0$, so that $D(x) = \overline{F}(x)^2$ for almost every $x \ge 0$. Both $D$ and $\overline{F}^2$ are right-continuous, as $D(x) = \Prob(X_1 + X_2 > x) - 2\overline{F}(x) + \overline{F}(x)^2$, so that the equality holds for every $x \ge 0$. At $x = 0$, with $q = \Prob(X = 0) < 1$, it reads $0 = (1 - q)^2$, a contradiction. Finally, $\min(X_1, X_2) \le \sqrt{X_1 X_2}$, so that $\E\min(X_1, X_2) \le \left(\E\sqrt{X}\right)^2$, and $\sqrt{X} \le 1 + X$, which give the remaining claims.

(c) The upper bound is Theorem \ref{thm:equiv}, and the lower bound follows from $\Prob(X_1 + \ldots + X_k > x) \ge \Prob(\max_i X_i > x) = 1 - (1 - \overline{F}(x))^k$ and the Bonferroni inequality. By (a), both bounds are asymptotic to $k \overline{F}(x)$.
\end{proof}

\begin{remark} \label{rem:moments}
Proposition \ref{prop:basic}(b) shows directly that no distribution with $\E\sqrt{X} < \infty$, and in particular no distribution with a regularly varying tail with index $-\alpha$, $\alpha > 1/2$, belongs to $\mathcal{S}_2$; Proposition \ref{prop:rv} below shows, more precisely, that the inequality defining $\mathcal{S}_2$ then fails at all sufficiently large levels. The condition $\E\min(X_1, X_2) = \infty$, i.e. $\int_0^\infty \overline{F}(x)^2\, dx = \infty$, is strictly stronger than $\E\sqrt{X} = \infty$, and it is relevant at the boundary tail index $1/2$: a distribution with $\overline{F}(x) = x^{-1/2} L(x)$ for all large $x$, where $L$ is slowly varying, can only belong to $\mathcal{S}_2$ if $\int_1^\infty L(x)^2 x^{-1}\, dx = \infty$. For instance, if $\overline{F}(x) = 1/(\sqrt{x} \log x)$ for all large $x$, then $\E\sqrt{X} = \infty$, but $\E\min(X_1, X_2) < \infty$, so that $F \notin \mathcal{S}_2$. For the Pareto distribution with tail index $1/2$, which belongs to $\mathcal{S}_2$, the integral $\int_0^\infty \overline{F}(x)^2\, dx$ diverges only logarithmically.
\end{remark}

\begin{proposition} \label{prop:rv}
If $\overline{F}$ is regularly varying with index $-\alpha$ with $\alpha > 1/2$, then $\Prob(X_1 + X_2 > x) > 2 \overline{F}(x)$ for all sufficiently large $x$. In particular, $F \notin \mathcal{S}_2$, and the Pareto distribution with tail index $\alpha$ belongs to $\mathcal{S}_2$ if and only if $\alpha \le 1/2$.
\end{proposition}

\begin{proof}
With $D$ as in the proof of Proposition \ref{prop:basic}(b), $\Prob(X_1 + X_2 > x) - 2 \overline{F}(x) = D(x) - \overline{F}(x)^2$. By regular variation, the measures $\Prob(X/x \in \cdot)/\overline{F}(x)$ converge weakly on $[\varepsilon, \infty)$ to $\nu_\alpha$, where $\nu_\alpha((y,\infty)) = y^{-\alpha}$, for every $\varepsilon > 0$. For $B_\varepsilon = \{y \in [\varepsilon, 1]^2 : y_1 + y_2 > 1\}$, whose boundary is $\nu_\alpha \otimes \nu_\alpha$-null, independence gives
$$
\liminf_{x \to \infty} \frac{D(x)}{\overline{F}(x)^2} \ge \lim_{x \to \infty} \frac{\Prob\left((X_1, X_2)/x \in B_\varepsilon\right)}{\overline{F}(x)^2} = \nu_\alpha \otimes \nu_\alpha(B_\varepsilon).
$$
The map $y \mapsto y^{-\alpha}$ transforms $\nu_\alpha$ restricted to $(0,1]$ into Lebesgue measure on $[1,\infty)$, and $\{y \in (0,1]^2 : y_1 + y_2 > 1\}$ into $R_\alpha$. Hence $\nu_\alpha \otimes \nu_\alpha(B_\varepsilon) \uparrow A(\alpha)$ as $\varepsilon \downarrow 0$, and $A(\alpha) > A(1/2) = 1$ by Lemma \ref{lem:area}. Therefore $D(x) > \overline{F}(x)^2$ for all large $x$. The last claim follows from this and the examples in Section \ref{sec:sufficient}.
\end{proof}

The consequences of Proposition \ref{prop:rv} for the one-pays-for-all arrangement with Pareto losses with tail index in $(1/2,1)$ are discussed in Section \ref{sec:beyond}.

Membership in $\mathcal{S}_2$ is not determined by the tail of the distribution alone.

\begin{proposition} \label{prop:tail_alone}
There exist distributions with $\overline{F}(x) = c\, x^{-\alpha}$ for all large $x$, for some $c > 0$ and $\alpha < 1/2$, which do not belong to $\mathcal{S}_2$.
\end{proposition}

\begin{proof}
Let $\Prob(X = 1) = 0.9$ and $\overline{F}(x) = 0.1\, x^{-0.3}$ for $x \ge 1$. For $x \in (1,2)$ we have $\Prob(X_1 + X_2 > x) = 1 > 0.2 \ge 2\overline{F}(x)$. A continuous example is obtained by spreading the atom over a small interval.
\end{proof}

\section{Heterogeneous agents: Pareto losses with different scales} \label{sec:noniid}

In this section, we investigate the behaviour of the one-pays-for-all arrangement for a pool of agents whose losses are not i.i.d. but have comparable tails. We restrict our attention here to the case where losses have Pareto distributions with different scaling parameters. More precisely, we assume that agent $i$ faces the loss
$$
X_i = c_i Z_i, \qquad i = 1, \ldots, n,
$$
where $Z_1, \ldots, Z_n$ are independent with the Pareto distribution $\Prob(Z_i > z) = \min(1, z^{-\alpha})$, $\alpha \le 1/2$, and $c_1, \ldots, c_n > 0$ are scale parameters; thus $\Prob(X_i > x) = \min\left(1, (x/c_i)^{-\alpha}\right)$. As before, $T = \sum_i X_i$, $J$ is the index of the largest loss, and agent $j$ pays $Y_j = T\, {\bf 1}(J = j)$ under the one-pays-for-all arrangement. Agents with larger scales are more likely to have the largest loss and hence to pay the aggregate loss, and it is not clear a priori that every agent benefits from the arrangement.

\subsection{The aggregate effect}

We first show that the sum of the losses satisfies a sum-of-tails bound. Its proof relies on the following extension of Lemma \ref{lem:pareto_two} to more than two summands, where $\Pi_1, \Pi_2, \ldots$ are as in Section \ref{sec:sufficient}.

\begin{lemma} \label{lem:pareto_k}
For all $k \ge 1$, $a_1, \ldots, a_k > 0$ and $y > 0$,
$$
\Prob\left(\sum_{i=1}^k a_i \Pi_i > y\right) \le \min\left(1, \sum_{i=1}^k \sqrt{\frac{a_i}{y}}\right),
$$
and $\Prob\left(\sum_{i=1}^k a_i \Pi_i > y\right) < \sum_{i=1}^k \sqrt{a_i/y}$ for $k \ge 2$.
\end{lemma}

\begin{proof}
The case $k = 1$ is clear, and the case $k = 2$ is Lemma \ref{lem:pareto_two}. For $c > 0$ and $y \in \mathbb{R}$, with the convention $c\, y^{-1/2} = \infty$ for $y \le 0$,
\begin{equation} \label{eq:min}
\min\left(1, c\, y^{-1/2}\right) = \Prob\left(c^2 \Pi' > y\right),
\end{equation}
as both sides equal $1$ for $y < c^2$ and $c\, y^{-1/2}$ for $y \ge c^2$. Assume that the claim holds for some $k$, let $c_k = \sum_{i=1}^k \sqrt{a_i}$, and let $\Pi'$ be independent of $\Pi_{k+1}$. Conditioning on $\Pi_{k+1}$ and using the induction hypothesis and \eqref{eq:min},
$$
\Prob\left(\sum_{i=1}^{k+1} a_i \Pi_i > y\right) \le \Prob\left(c_k^2 \Pi' + a_{k+1} \Pi_{k+1} > y\right) < \frac{c_k + \sqrt{a_{k+1}}}{\sqrt{y}},
$$
by Lemma \ref{lem:pareto_two}. As the LHS is also at most $1$, this completes the induction.
\end{proof}

\begin{proposition} \label{prop:aggregate}
For all $x > 0$,
$$
\sum_{j=1}^n \Prob(Y_j > x) = \Prob(T > x) < \sum_{j=1}^n \Prob(X_j > x).
$$
In particular, the expected number of agents whose payment exceeds $x$ is smaller under the arrangement than without risk sharing, for every $x > 0$.
\end{proposition}

\begin{proof}
The identity holds as exactly one agent pays $T$. For the inequality, let $c = \max_i c_i$. If $x < c$, then $\Prob(X_j > x) = 1$ for an agent $j$ with $c_j = c$, and, as $n \ge 2$ and $\Prob(X_i > x) > 0$ for all $i$, $\sum_i \Prob(X_i > x) > 1 \ge \Prob(T > x)$. Now let $x \ge c$, and let $r = 1/(2\alpha) \ge 1$ and $A_i = (x/c_i)^{2\alpha} \ge 1$, so that $\Prob(X_i > x) = A_i^{-1/2}$. As $\Prob(\Pi^r > z) = \min(1, z^{-\alpha})$ for $z > 0$, we may assume that $Z_i = \Pi_i^r$ for all $i$. Then $c_i A_i^r = x$, so that, if $\Pi_i \le A_i$ for all $i$, then, as $r \ge 1$,
$$
T = \sum_{i=1}^n c_i \Pi_i^r = x \sum_{i=1}^n \left(\frac{\Pi_i}{A_i}\right)^r \le x \sum_{i=1}^n \frac{\Pi_i}{A_i},
$$
while, if $\Pi_j > A_j$ for some $j$, then $\sum_i \Pi_i/A_i > 1$. In both cases,
$$
\{T > x\} \subseteq \left\{\sum_{i=1}^n \frac{\Pi_i}{A_i} > 1\right\},
$$
and Lemma \ref{lem:pareto_k}, applied with weights $a_i = 1/A_i$ and $y = 1$, gives $\Prob(T > x) < \sum_i A_i^{-1/2} = \sum_i \Prob(X_i > x)$.
\end{proof}

\subsection{A structural representation}

Since all statements below are invariant under a common rescaling of all losses, we may and do assume that $\min_i c_i = 1$, so that $c_i \ge 1$ for all $i$.

\begin{lemma} \label{lem:conditioned}
Let $E = \bigcap_{i=1}^n \{Z_i \ge c_i\}$. Then $(X_1, \ldots, X_n)$ has the same distribution as $(Z_1, \ldots, Z_n)$ conditionally on $E$. Consequently, conditionally on the unordered values of the losses, all assignments of these values to the agents that are compatible with the scales, in the sense that agent $i$ receives a value at least $c_i$, are equally likely.
\end{lemma}

\begin{proof}
The random variables $Z_i$ are independent, and $Z_i$ conditionally on $\{Z_i \ge c_i\}$ has the Pareto distribution with tail index $\alpha$ and scale $c_i$, i.e. the distribution of $X_i$. For the second claim, given the order statistics of $(Z_1, \ldots, Z_n)$, the assignment of the values to the indices is uniformly distributed over all permutations, as the $Z_i$'s are independent and identically distributed, and conditioning on $E$ restricts it to the compatible assignments.
\end{proof}

Lemma \ref{lem:conditioned} also yields an explicit formula for the probability that a given agent has the largest loss. With $b_i = c_i^{-\alpha}$, the random variables $X_i^{-\alpha}$ are independent and uniformly distributed on $(0, b_i]$, and $X_j$ is the largest loss if and only if $X_j^{-\alpha}$ is the smallest of these, so that
$$
\Prob(J = j) = \frac{1}{b_j} \int_0^{b_j} \prod_{i \ne j} \left(1 - \frac{v}{b_i}\right)^+ dv.
$$

The next result reduces the comparison between $Y_j$ and $X_j$ to a single inequality conditional on agent $j$ having the largest loss.

\begin{proposition} \label{prop:reduction}
Agent $j$ benefits from the arrangement, i.e. $Y_j \le_{st} X_j$, if, for all $x \ge c_j$,
\begin{equation} \label{eq:cond_ineq}
\Prob(T > x, \ J = j) \le \E\left[\#\{i : X_i > x\};\ J = j\right].
\end{equation}
\end{proposition}

\begin{proof}
For $x < c_j$ we have $\Prob(X_j > x) = 1$. Let $x \ge c_j$, let $S = \sum_i Z_i$, and let $z_{(1)} > \ldots > z_{(n)}$ be the order statistics of $(Z_1, \ldots, Z_n)$. For a set $W$ of $n - 1$ values, let $N_j(W)$ be the number of bijections $\tau$ from $\{1, \ldots, n\} \setminus \{j\}$ to $W$ with $\tau(i) \ge c_i$ for all $i \ne j$. By Lemma \ref{lem:conditioned} and its proof, conditionally on the order statistics,
$$
\Prob\left(Z_j = z_{(1)},\ S > x,\ E \,\big|\, \cdot\right) = \frac{1}{n!}\, {\bf 1}(S > x)\, \varphi_j, \qquad \varphi_j = {\bf 1}(z_{(1)} \ge c_j)\, N_j\left(\{z_{(2)}, \ldots, z_{(n)}\}\right),
$$
$$
\Prob\left(Z_j > x,\ E \,\big|\, \cdot\right) = \frac{1}{n!} \sum_{k=1}^n {\bf 1}(z_{(k)} > x,\ z_{(k)} \ge c_j)\, N_j\left(\{z_{(1)}, \ldots, z_{(n)}\} \setminus \{z_{(k)}\}\right).
$$
Removing a smaller value leaves larger values for the other agents, so that any compatible bijection for $\{z_{(2)}, \ldots, z_{(n)}\}$ yields one for the set obtained by removing $z_{(k)}$, by replacing every value with the value of the same rank. Hence $N_j\left(\{z_{(1)}, \ldots, z_{(n)}\} \setminus \{z_{(k)}\}\right) \ge N_j\left(\{z_{(2)}, \ldots, z_{(n)}\}\right)$. Moreover, as $x \ge c_j$, $z_{(k)} > x$ implies $z_{(k)} \ge c_j$ and $z_{(1)} \ge c_j$. Therefore
$$
\Prob\left(Z_j > x,\ E \,\big|\, \cdot\right) \ge \frac{1}{n!}\, \#\{i : Z_i > x\}\, \varphi_j.
$$
Taking expectations, and noting that $\E[G\, \varphi_j]/n! = \E[G;\ Z_j = z_{(1)},\ E]$ for every function $G$ of the order statistics, we obtain
$$
\Prob(Z_j > x,\ E) - \Prob(Z_j = z_{(1)},\ S > x,\ E) \ge \E\left[\#\{i : Z_i > x\} - {\bf 1}(S > x);\ Z_j = z_{(1)},\ E\right].
$$
Dividing by $\Prob(E)$ and using Lemma \ref{lem:conditioned}, $\Prob(X_j > x) - \Prob(Y_j > x) \ge \E\left[\#\{i : X_i > x\} - {\bf 1}(T > x);\ J = j\right]$, which is non-negative under \eqref{eq:cond_ineq}.
\end{proof}

Summing \eqref{eq:cond_ineq} over $j$ gives $\Prob(T > x) \le \E\,\#\{i : X_i > x\} = \sum_i \Prob(X_i > x)$, which holds by Proposition \ref{prop:aggregate}. The question is whether \eqref{eq:cond_ineq} holds for each $j$ separately.

\subsection{Agents whose fellow agents share a common scale}

\begin{theorem} \label{thm:common}
Assume that all agents other than agent $j$ have the same scale. Then $Y_j \le_{st} X_j$, whatever the scale of agent $j$.
\end{theorem}

\begin{proof}
Let $c$ be the common scale of the agents $i \ne j$. We verify the inequality obtained in the proof of Proposition \ref{prop:reduction} before conditioning on $E$, i.e. we show that $\E\left[\varphi_j \left(\#\{i : Z_i > x\} - {\bf 1}(S > x)\right)\right] \ge 0$ for $x \ge c_j$, where $\varphi_j$ is as in that proof.

{\em Case $c \le c_j$.} By rescaling, $c = 1 \le c_j$. Then all values are at least $c$, so that $N_j(W) = (n-1)!$ for every $W$, and $\varphi_j = (n-1)!\, {\bf 1}(z_{(1)} \ge c_j)$. As $x \ge c_j$, $\#\{i : Z_i > x\} > 0$ implies $z_{(1)} \ge c_j$, so that
$$
\E\left[\varphi_j\, \#\{i : Z_i > x\}\right] = (n-1)!\, \E\, \#\{i : Z_i > x\} = (n-1)!\, n\, \Prob(Z_1 > x),
$$
while $\E\left[\varphi_j\, {\bf 1}(S > x)\right] \le (n-1)!\, \Prob(S > x)$. The claim follows from $\Prob(S > x) \le n \Prob(Z_1 > x)$, which holds by Theorem \ref{thm:equiv}, as the Pareto distribution with tail index $\alpha \le 1/2$ belongs to $\mathcal{S}_2$.

{\em Case $c \ge c_j$.} By rescaling, $c_j = 1 \le c$. Then $N_j(W) = (n-1)!\, {\bf 1}(\min W \ge c)$, and, as the smallest of $z_{(2)}, \ldots, z_{(n)}$ is $z_{(n)} = \min_i Z_i$, $\varphi_j = (n-1)!\, \prod_{i=1}^n {\bf 1}(Z_i \ge c)$. Conditionally on $\{Z_i \ge c \text{ for all } i\}$, the $Z_i$'s are independent with the Pareto distribution with tail index $\alpha$ and scale $c$, which belongs to $\mathcal{S}_2$. Hence, by Theorem \ref{thm:equiv},
$$
\E\left[\varphi_j \left(\#\{i : Z_i > x\} - {\bf 1}(S > x)\right)\right] = (n-1)!\, \Prob(\min_i Z_i \ge c)\, \E\left[n\, {\bf 1}(Z'_1 > x) - {\bf 1}(Z'_1 + \ldots + Z'_n > x)\right] \ge 0,
$$
where $Z'_1, \ldots, Z'_n$ are independent with the Pareto distribution with tail index $\alpha$ and scale $c$.
\end{proof}

\begin{corollary} \label{cor:two}
For $n = 2$ and any scales $c_1, c_2 > 0$, both agents benefit from the arrangement: $Y_1 \le_{st} X_1$ and $Y_2 \le_{st} X_2$.
\end{corollary}

\subsection{The general case}

When the agents other than $j$ have several different scales, the function $\varphi_j$ is no longer a product over the values, and the argument above does not apply directly. We collect some evidence for the general case.

\begin{remark}
We have computed $\Prob(Y_j > x) = \E\left[\Prob\left(X_j > \max(M_{-j}, x - S_{-j}) \,|\, M_{-j}, S_{-j}\right)\right]$, where $M_{-j}$ and $S_{-j}$ are the maximum and the sum of the losses of the agents other than $j$, by Monte Carlo simulation of the latter, for three agents, $\alpha \in \{0.4, 0.45, 0.5\}$, and scales such as $(1,10,100)$ and $(1, 100, 10^4)$, which are not covered by Theorem \ref{thm:common}, over levels ranging from below the smallest scale to $10^4$ times the largest one. For $\alpha \in \{0.4, 0.45\}$, every agent was strictly better off at every level considered, while for $\alpha = 1/2$ all differences were within the Monte Carlo error, consistently with a very small benefit.
\end{remark}

\begin{conjecture}
For Pareto losses with a common tail index $\alpha \le 1/2$ and arbitrary scales, $Y_j \le_{st} X_j$ for every agent $j$, for any number of agents.
\end{conjecture}

\begin{remark}
For two agents with Pareto losses with different tail indices $\alpha_1, \alpha_2$, coordinates analogous to those used in the proof of Lemma \ref{lem:pareto_two} show that, at every level $x$ above both scales,
$$
\Prob(X_1 > x) - \Prob(Y_1 > x) = \Prob(X_1 > x)\, \Prob(X_2 > x) \left(\frac{\alpha_1}{\alpha_1 + \alpha_2} - \mathcal{I}(x)\right),
$$
where $\mathcal{I}(x)$ depends on the scales, is at most
$$
\mathcal{I} = \int_{1/2}^1 \left[(1-u)^{-\alpha_2} - u^{-\alpha_2}\right] \alpha_1 u^{-\alpha_1 - 1}\, du,
$$
and converges to $\mathcal{I}$ as $x \to \infty$. Hence agent $1$ benefits at all such levels if and only if $\mathcal{I} \le \alpha_1/(\alpha_1 + \alpha_2)$, and similarly for agent $2$. Numerically, both conditions hold whenever $\alpha_1, \alpha_2 \le 1/2$. If one of the tail indices exceeds $1/2$, it is the agent with the heavier tail who may be worse off at high levels: this agent usually has the larger loss and pays the sum, but is rarely relieved by the other agent.
\end{remark}

\section{Beyond the class \texorpdfstring{$\mathcal{S}_2$}{S2}: Pareto losses with tail index in \texorpdfstring{$(1/2,1)$}{(1/2,1)}} \label{sec:beyond}

Pareto losses with tail index $\alpha \in (1/2, 1)$ still have infinite mean, but, by Proposition \ref{prop:rv}, their distribution does not belong to $\mathcal{S}_2$. In this section we return to homogeneous agents and show that, for such losses, the one-pays-for-all arrangement reduces the value-at-risk at moderate levels but increases it at extreme levels, and we identify the threshold between the two regimes.

Throughout this section, $X_1, \ldots, X_n$ are independent with the Pareto distribution $\overline{F}(x) = \min\left(1, (x/m)^{-\alpha}\right)$, where $\alpha \in (1/2, 1)$ and $m > 0$, and $Y_j = T\, {\bf 1}(J = j)$ is the payment of agent $j$ under the arrangement of Section \ref{sec:iid}. By Theorem \ref{thm:dominance}(d), $\Var_\beta(Y_j) = 0 < \Var_\beta(X_j)$ for all $\beta \in [1/n, 1)$, so that the arrangement is always beneficial at levels $\beta \ge 1/n$; the question is what happens at smaller levels.

\subsection{Extreme levels}

\begin{proposition} \label{prop:far_tail}
For every $n \ge 2$,
$$
\liminf_{x \to \infty} \frac{\Prob(Y_j > x) - \Prob(X_j > x)}{\overline{F}(x)^2} \ge \frac{n-1}{2} \left(A(\alpha) - 1\right) > 0.
$$
In particular, there exists $x^*$ such that $\Prob(Y_j > x) > \Prob(X_j > x)$ for all $x > x^*$, and $\Var_\beta(Y_j) > \Var_\beta(X_j)$ for all sufficiently small $\beta > 0$.
\end{proposition}

\begin{proof}
By scaling, we may assume that $m = 1$, so that $\overline{F}(x) = x^{-\alpha}$ for $x \ge 1$, and $F$ has the density $f(x) = \alpha x^{-\alpha-1}$, $x \ge 1$. By Lemma \ref{lem:reduction}, $\Prob(Y_j > x) - \Prob(X_j > x) = \left(\Prob(S_n > x) - n \overline{F}(x)\right)/n$, so that it suffices to show that
$$
\liminf_{x \to \infty} \frac{\Prob(S_n > x) - n \overline{F}(x)}{\overline{F}(x)^2} \ge \binom{n}{2} \left(A(\alpha) - 1\right).
$$
For $x > 2$, consider the events $A_i = \{X_i > x\}$, $i = 1, \ldots, n$, and $E_{il} = \{X_i \le x, \ X_l \le x, \ X_i + X_l > x\}$, $1 \le i < l \le n$, all of which are contained in $\{S_n > x\}$. By the Bonferroni inequality, $\Prob(S_n > x)$ is at least the sum of the probabilities of these events minus the sum of the probabilities of the intersections of any two of them. The sum of the probabilities equals $n \overline{F}(x) + \binom{n}{2} D(x)$, where $D(x) = \Prob(E_{12})$, and, by the proof of Proposition \ref{prop:rv}, $\liminf_{x \to \infty} D(x)/\overline{F}(x)^2 \ge A(\alpha)$. The intersections are of the following types:
\begin{itemize}
\item $A_i \cap A_l$, $i \ne l$, with probability $\overline{F}(x)^2$, for $\binom{n}{2}$ pairs;
\item $A_i \cap E_{il} = \emptyset$, and $A_i \cap E_{lk}$ with $i \notin \{l, k\}$, with probability $\overline{F}(x) D(x)$;
\item $E_{il} \cap E_{kr}$ with $\{i,l\} \cap \{k,r\} = \emptyset$, with probability $D(x)^2$;
\item $E_{il} \cap E_{ik}$ with $l \ne k$, with probability at most
$$
G(x) = \Prob(X_1 \le x, \ X_2 \le x, \ X_3 \le x, \ X_1 + X_2 > x, \ X_1 + X_3 > x).
$$
\end{itemize}
As $\overline{F}(x)^2 = x^{-2\alpha}$ and $\alpha < 1$, it therefore suffices to show that $D(x) = O(x^{-2\alpha})$ and $G(x) = O(x^{-\alpha-1} + x^{-3\alpha}) = o(x^{-2\alpha})$.

On $E_{12}$, $\max(X_1, X_2) > x/2$. As $f(u) \le \alpha (x/2)^{-\alpha-1}$ for $u \ge x/2$,
$$
D(x) \le 2 \int_{x/2}^{x-1} (x-u)^{-\alpha} f(u)\, du + 2 \Prob(x - 1 < X_1 \le x) \le 2\alpha \left(\frac{x}{2}\right)^{-\alpha-1} \int_1^{x/2} s^{-\alpha}\, ds + 2 f(x-1) = O(x^{-2\alpha}).
$$
For $G(x)$, consider first the event that $X_1 > x/2$, on which $X_2, X_3 > x - X_1$. As $2\alpha > 1$, its probability is at most
$$
\int_{x/2}^{x-1} (x-u)^{-2\alpha} f(u)\, du + \Prob(x - 1 < X_1 \le x) \le \alpha \left(\frac{x}{2}\right)^{-\alpha-1} \int_1^\infty s^{-2\alpha}\, ds + f(x-1) = O(x^{-\alpha-1}).
$$
On the event that $X_1 \le x/2$, we have $W = \min(X_2, X_3) \in (x/2, x]$ and $X_1 > x - W$. As $W$ has the density $2\overline{F}(w) f(w) = 2\alpha w^{-2\alpha-1} \le 2\alpha (x/2)^{-2\alpha-1}$ for $w \ge x/2$, the probability of this event is at most
$$
\Prob(x - 1 < W \le x) + \E\left[(x - W)^{-\alpha};\ x/2 < W \le x - 1\right] \le 2\alpha \left(\frac{x}{2}\right)^{-2\alpha-1} \left(1 + \int_1^{x/2} s^{-\alpha}\, ds\right) = O(x^{-3\alpha}).
$$
This proves the first claim. For the last claim, let $v = \Var_\beta(X_j) = m \beta^{-1/\alpha}$, so that $\Prob(X_j > v) = \beta$. For $\beta$ small enough, $v > x^*$, so that $\Prob(Y_j > v) > \beta$, and, by right-continuity, $\Prob(Y_j > x) > \beta$ also for $x$ slightly larger than $v$, so that $\Var_\beta(Y_j) > v$.
\end{proof}

\subsection{Two agents: an explicit threshold}

For two agents, the comparison can be made explicit. For $t \in (0,1]$, let
$$
a_\alpha(t) = \left|R_\alpha \cap [1, 1/t]^2\right|
$$
be the area of the part of the region $R_\alpha$ of Section \ref{sec:sufficient} contained in the square $[1, 1/t]^2$.

\begin{lemma} \label{lem:decomp_alpha}
\begin{itemize}
\item[(a)] For $x \ge m$ and $t = \overline{F}(x)$, $\Prob(X_1 + X_2 > x) = 2t - t^2 \left(1 - a_\alpha(t)\right)$.
\item[(b)] The function $a_\alpha$ is continuous and strictly decreasing on $(0,1]$, with $a_\alpha(1) = 0$ and $a_\alpha(t) \to A(\alpha) > 1$ as $t \downarrow 0$, and $a_\alpha(1/2) < 1$.
\item[(c)] For every $t \in (0,1)$, $a_\alpha(t)$ is strictly increasing in $\alpha \in (1/2,1)$, and $a_\alpha(t) \to a_{1/2}(t) < 1$ as $\alpha \downarrow 1/2$, and $a_\alpha(t) \to a_1(t)$ as $\alpha \uparrow 1$, where $a_1(t) > 1$ for $t < 1/2$.
\end{itemize}
\end{lemma}

\begin{proof}
(a) As in the proof of Lemma \ref{lem:pareto_two}, the event $\{X_1 + X_2 > x\}$ is the disjoint union of $\{X_1 > x\} \cup \{X_2 > x\}$, which has probability $2t - t^2$, and $E = \{X_1 \le x, \ X_2 \le x, \ X_1 + X_2 > x\}$. The random variables $V_i = (X_i/m)^{-\alpha}$ are independent and uniformly distributed on $(0,1]$, and $X_i = x (V_i/t)^{-1/\alpha}$. The change of variables $V_i = t w_i$, with Jacobian $t^2$, gives $\Prob(E) = t^2 a_\alpha(t)$.

(b) Continuity and the limit follow by monotone convergence, and $A(\alpha) > 1$ by Lemma \ref{lem:area}. For $t' < t$, the region $R_\alpha \cap \left([1, 1/t']^2 \setminus [1, 1/t]^2\right)$ contains the set $\{w_1 \in (1/t, 1/t'], \ 1 \le w_2 < (1 - w_1^{-1/\alpha})^{-\alpha}\}$, which has positive area. Finally, for $w \in (1, 2]$ we have $w^{-1/\alpha} < w^{-1}$, so that $R_\alpha \cap [1,2]^2$ is contained in $\{w \in [1,2]^2 : w_1^{-1} + w_2^{-1} > 1\}$, which has area $1$, and the difference contains a neighbourhood of $(2,2)$ in $[1,2]^2$, as $2 \cdot 2^{-1/\alpha} < 1$. Hence $a_\alpha(1/2) < 1$.

(c) The region $R_\alpha$ increases strictly with $\alpha$, as in the proof of Lemma \ref{lem:area}, and the limits follow by monotone convergence within the bounded square $[1, 1/t]^2$. Moreover, $a_{1/2}(t) < A(1/2) = 1$, and, for $t < 1/2$, $a_1(t) > a_1(1/2) = 1$, since $R_1 \cap [1,2]^2$ has area $1$ and $a_1$ is strictly decreasing.
\end{proof}

\begin{theorem} \label{thm:two_beyond}
Let $n = 2$. There is a unique $\gamma_\alpha \in (0, 1/2)$ such that $a_\alpha(\gamma_\alpha) = 1$, and, with $x_\alpha = m\, \gamma_\alpha^{-1/\alpha}$,
$$
\Prob(Y_j > x) < \Prob(X_j > x) \quad \text{for } x < x_\alpha, \qquad \Prob(Y_j > x) > \Prob(X_j > x) \quad \text{for } x > x_\alpha.
$$
Consequently, for $\beta \in (0,1) \setminus \{\gamma_\alpha\}$,
$$
\Var_\beta(Y_j) < \Var_\beta(X_j) \quad \text{if } \beta > \gamma_\alpha, \qquad \Var_\beta(Y_j) > \Var_\beta(X_j) \quad \text{if } \beta < \gamma_\alpha.
$$
Moreover, $\gamma_\alpha$ is strictly increasing in $\alpha$, $\gamma_\alpha \to 0$ as $\alpha \downarrow 1/2$, and $\gamma_\alpha \to 1/2$ as $\alpha \uparrow 1$.
\end{theorem}

\begin{proof}
For $x < m$, $\Prob(Y_j > x) = 1/2 < 1 = \Prob(X_j > x)$. For $x \ge m$ and $t = \overline{F}(x)$, Lemmas \ref{lem:reduction} and \ref{lem:decomp_alpha}(a) give
$$
\Prob(Y_j > x) - \Prob(X_j > x) = \frac{1}{2} \Prob(X_1 + X_2 > x) - t = -\frac{t^2}{2} \left(1 - a_\alpha(t)\right).
$$
By Lemma \ref{lem:decomp_alpha}(b), $a_\alpha(t) - 1$ is continuous and strictly decreasing in $t$, positive for small $t$ and negative at $t = 1/2$, which gives the existence and uniqueness of $\gamma_\alpha \in (0,1/2)$ and the first claim, as $t = \overline{F}(x)$ is decreasing in $x$. For the value-at-risk, if $\beta \ge 1/2$, then $\Var_\beta(Y_j) = 0 < \Var_\beta(X_j)$. If $\beta < 1/2$, let $v = \Var_\beta(X_j) = m \beta^{-1/\alpha}$, so that $\Prob(X_j > v) = \beta$. If $\beta > \gamma_\alpha$, then $v < x_\alpha$, hence $\Prob(Y_j > v) < \beta$ and, by continuity, $\Var_\beta(Y_j) < v$. If $\beta < \gamma_\alpha$, then $v > x_\alpha$, hence $\Prob(Y_j > x) > \beta$ for all $x$ in a neighbourhood of $v$, and $\Var_\beta(Y_j) > v$.

Finally, by Lemma \ref{lem:decomp_alpha}(c), $a_\alpha(t)$ is strictly increasing in $\alpha$ and strictly decreasing in $t$, so that $\gamma_\alpha$ is strictly increasing in $\alpha$. For fixed $t \in (0, 1/2)$, $a_\alpha(t) < 1$ for $\alpha$ close to $1/2$, so that $\gamma_\alpha < t$, and $a_\alpha(t) > 1$ for $\alpha$ close to $1$, so that $\gamma_\alpha > t$. This proves the limits.
\end{proof}

\subsection{Numerical illustration}

The following table gives the threshold levels for Pareto losses with tail index $\alpha \in \{0.6, 0.75, 0.9\}$ and pools of $n$ agents: the arrangement reduces the value-at-risk of every agent at levels above the threshold and increases it at levels below. For $n = 2$, the threshold is $\gamma_\alpha$ of Theorem \ref{thm:two_beyond}, computed from $a_\alpha$ by numerical integration. For $n \ge 3$, the thresholds were estimated by Monte Carlo simulation of $\Prob(S_n > x)/n - \overline{F}(x)$, which changed sign once below the level $1/n$ in all cases considered except $\alpha = 0.9$, $n = 10$, where no change of sign could be detected below $1/n$.
\begin{center}
\begin{tabular}{c|cccc}
$\alpha$ & $n = 2$ & $n = 3$ & $n = 5$ & $n = 10$ \\
\hline
$0.60$ & $0.306$ & $0.21$ & $0.13$ & $0.07$ \\
$0.75$ & $0.451$ & $0.31$ & $0.19$ & $0.10$ \\
$0.90$ & $0.494$ & $0.33$ & $0.20$ & $\approx 0.10$
\end{tabular}
\end{center}
The thresholds are of the order of $1/n$, which is the level above which the arrangement is trivially beneficial, and they move closer to $1/n$ as $\alpha$ increases. Thus, for tail indices in $(1/2,1)$, the arrangement trades a reduction of the probability of moderate payments for an increase of the probability of extreme ones, and its benefit is restricted to levels that are not much smaller than $1/n$.

\begin{remark} \label{rem:freq_sev}
The thresholds above apply to losses that occur with certainty. Consider instead two agents whose losses are $I_1 X_1$ and $I_2 X_2$, where $(I_1, I_2)$ is a pair of indicators, with an arbitrary joint distribution, independent of $(X_1, X_2)$, $p_1 = \Prob(I_1 = 1)$ and $\Prob(I_1 = I_2 = 1) > 0$, and where the agent with the largest loss pays the aggregate loss $I_1 X_1 + I_2 X_2$. Arguing as in Lemma \ref{lem:reduction}, the payment $Y_1$ of agent $1$ satisfies
$$
\Prob(Y_1 > x) - \Prob(I_1 X_1 > x) = \Prob(I_1 = I_2 = 1) \left(\frac{1}{2} \Prob(X_1 + X_2 > x) - \overline{F}(x)\right),
$$
and the argument of Theorem \ref{thm:two_beyond} shows that, for $\beta < p_1$, $\Var_\beta(Y_1) < \Var_\beta(I_1 X_1)$ if $\beta > \gamma_\alpha p_1$ and $\Var_\beta(Y_1) > \Var_\beta(I_1 X_1)$ if $\beta < \gamma_\alpha p_1$. For rare catastrophic events, the threshold $\gamma_\alpha p_1$ is small: for instance, for $\alpha = 0.75$ and $p_1 = 0.01$, the arrangement reduces the value-at-risk of agent $1$ at all levels $\beta > 0.0045$, including the level $\beta = 0.005$.
\end{remark}

\section*{Acknowledgement} The author is grateful to Daniela Escobar for many stimulating discussions on risk sharing and for comments on an earlier draft of this paper.

\end{document}